\documentclass[11pt,a4paper]{article}
\usepackage{pstricks,pst-plot} 
\usepackage[utf8]{inputenc}
\usepackage[english]{babel}

\usepackage{psfrag}
\usepackage{amsmath,amssymb,cite}
\usepackage{latexsym}
\usepackage[dvips]{graphicx}
\usepackage{subcaption}
\usepackage{afterpage,color}
\usepackage[color=green!40]{todonotes}
\usepackage[normalem]{ulem}

\usepackage{caption}

\DeclareMathOperator*{\argmin}{argmin}

\newcommand{\zb}{\overline{z}}

\newcommand{\ds}{\displaystyle}
\newcommand{\nexto}{\kern -0.54em}
\newcommand{\dR}{{\mathbb{R}}}

\newcommand{\proofbox}{\hspace{\fill}{$\Box$}}

\newtheorem{corollary}{Corollary}
\newtheorem{proposition}{Proposition}

\newtheorem{remark}{Remark}

\newenvironment{proof}{Proof.}{\proofbox}

\usepackage{hyperref}

\hypersetup{
    colorlinks=true,
    linkcolor=blue,
    filecolor=magenta,      
    urlcolor=cyan,
    citecolor=red,
}
 
\begin{document}


\title{\bf Optimal Control of a Dynamical Network}

\author{
Regina S.~Burachik\thanks{School of Mathematical Sciences, Adelaide University, Adelaide SA 5005, Australia. \\ {\tt E-mail: regina.burachik@adelaide.edu.au}\,.}
\and
C.~Yal{\c c}{\i}n Kaya\thanks{School of Mathematical Sciences, Adelaide University, Adelaide SA 5005, Australia. \\ {\tt E-mail: yalcin.kaya@adelaide.edu.au}\,.}
\and
M.~Mustafa Rizvi\thanks{Independent Researcher, Melbourne, Australia. \\
{\tt E-mail: rizmm001@mymail.unisa.edu.au}}
}

\maketitle

\begin{abstract} {\sf  
\noindent We consider the problem of designing the flight trajectory of an uncrewed aerial vehicle (UAV) or a drone so that connectivity with a pair of ground nodes, which might as well be in motion, is maximized.  We introduce a new, nonsmooth function of position and time that associates the network connection level with the second largest distance (which also evolves with time) between the nodes of the network. We present an optimal control model where the $L^1$-norm of the second largest distance is to be minimized subject to the point-mass dynamics of the UAV.  The UAV is controlled by its linear and angular velocities, both of which are constrained.  By means of a maximum principle for nonsmooth optimal control problems, we write down the necessary conditions of optimality, which in turn lead to bang--bang and singular types of optimal controls.  Under certain assumptions, we rule out chattering by checking the generalized Legendre–Clebsch condition and the order of singularity.  We discretize the problem, carry out numerical experiments under three scenarios, and illustrate that the necessary conditions of optimality are numerically verified.}
\end{abstract}

\begin{verse}
\end{verse}

\begin{verse} {\bf 2020 Mathematics subject classification.} {\sf 49K15, 65K10, 90C30}
\end{verse}

\pagestyle{myheadings}
\markboth{}{\sf\scriptsize Optimal Control of a Dynamical Network\ \ by R. S. Burachik, C. Y. Kaya \& M. M. Rizvi}

\section{Introduction}

We consider a network of mobile nodes, i.e., nodes that move over time, along with an additional node representing an uncrewed aerial vehicle (UAV)\footnote{In the literature, the acronym UAV was originally used for an {\em unmanned} aerial vehicle, but over time ``unmanned'' has been replaced by gender-neutral ``uncrewed'' or ``uninhabited''.  We prefer to use ``uncrewed''.}, or drone, at a constant altitude.  Our aim is to design the flight trajectory of the UAV so as to (in some sense) maximize connectivity, i.e., maximize the capacity and ability to communicate with the ground nodes.  We will refer to the connectivity of a network as a measure of the {\em network connection level}~(NCL).

Dynamical networks that involve UAVs are becoming more and more relevant for practical applications. Recent progress in drone technology is generating a wealth of research into UAV-enabled communication networks. Indeed, UAVs can be used as multifunctional mobile terminals that can perform tasks such as search and rescue \cite{Yanmaz}, surveillance \cite{XuZhangLiu,LuDingGao}, data acquisition \cite{ZhanZeng}, remote sensing \cite{Ebrahimi}, and resource allocation \cite{ZengZhangDiSong}. In addition, UAVs can significantly improve wireless links in terms of channel bandwidth and system capacity \cite{DingChenWu,ZhangZhangHe,KangChun}. Due to their high mobility and rapid deployment capabilities, UAVs are being applied in an increasing number of scenarios \cite{JinYuKua,JinPangKua}. 

Networks involving a UAV and ground nodes, stationary or in motion, were previously considered; see, for example, \cite{Hui-Phillips-2017} and the references therein.  The reference~\cite{Hui-Phillips-2017} considers certain tactical scenarios and uses computer models to design discrete UAV flight trajectories that maximize the signal-to-noise ratio or ensure connectivity is maintained at all fixed (discrete) times.  In the current paper, we take a different approach and propose an optimal control model to maximize network connectivity in a continuum.  We present optimality conditions using a maximum principle, derive expressions for optimal controls, carry out numerical experiments under various (tactical) scenarios, and numerically verify these conditions so that the numerical solutions are critical points for the problem.

In Section~\ref{sec:NCL}, we identify that the NCL is the reciprocal of the second largest distance in a network of two ground nodes and the UAV (Proposition~\ref{prop:NCL}). Therefore, we observe that the NCL at any given time and position can be statically, i.e., instantaneously maximized by minimizing the second longest edge of the network; in other words, the second largest distance between the nodes of the network at a fixed time $t$ and position can be minimized.  However, the second largest distance evolves with time and position; so we define a function~$\varphi$ of time $t$ and position $(x(t),y(t))$ in~\eqref{fun:phi} as the second largest distance in the network.  We also note that the UAV is a dynamical system whose behaviour over a time interval is governed by a set of ODEs.  Therefore, it is sensible to minimize some measure of the second largest distance over this time interval in which the network is operational.  That is what we consider in Section~\ref{sec:opt_control}, where we formulate and propose the resulting optimal control problem.

The proposed optimal control problem, called Problem~(NCL), is concerned with maximizing connectivity, which in our case is minimizing the $L^1$-norm of the function $\varphi(x(t),y(t),t)$, subject to the system of ODEs that represent the point-mass dynamics of the UAV, along with boundary conditions.  While the Cartesian coordinates~$x$ and $y$ and the orientation angle~$\theta$ constitute the dependent variables of the ODE system, called the {\em state variables}, the linear and angular velocities $v$ and $u$, respectively, are {\em the control variables} with box constraints imposed on them.

Due to the fact that $\varphi(\cdot,\cdot,t)$ is nonsmooth, i.e., nondifferentiable in $x$ and $y$, Problem~(NCL) is a nonsmooth optimal control problem, for which we resort to a specialized maximum principle from~\cite[Theorem~22.26]{Clarke2013} in Section~\ref{sec:max_principle}.  The kind of nonsmoothness we have especially affects the way the equations for the adjoint variables associated with Problem~(NCL) are written.  The ensuing necessary conditions of optimality result in optimal controls $v$ and $u$ of {\em bang--bang } or {\em singular} type.  An optimal control is bang--bang when its values switch between the upper and lower values, or it takes on just one of its bounds without switching.  On the other hand, singularity arises when an optimal control cannot be judged to be of bang--bang type.  

In Section~\ref{sec:bang_singular}, we provide an expression for the case where $u$ is singular (Proposition~\ref{prop:u_sing}), which ultimately helps us explain or verify the solutions we obtain for some of the example scenarios that we consider.  

It is well known that in the presence of singular control,  optimal control problems might exhibit chattering, that is, bang--bang optimal control might manifest itself with infinitely many switchings, an event also known as Fuller’s phenomenon~\cite{Borisov2000}.  We rule out chattering of $u$ for the case where $v$ is not singular, by proving that the generalized Legendre--Clebsch condition holds for a singular $u$ and observing that $u$ has an order of singularity of one (Proposition~\ref{prop:GLC} and Corollary~\ref{cor:no_chattering}).

Problem~(NCL) is an infinite-dimensional optimization problem where the decision variables are functions.  Therefore, unless discretized, it is not possible to obtain a numerical (approximate) solution to Problem~(NCL).  In Section~\ref{sec:discretization}, we discretize Problem~(NCL) using the Euler scheme, giving rise to a large-scale finite dimensional optimization problem.

In Section~\ref{sec:numerical}, we carry out numerical experiments under three scenarios, implementing the optimization modelling language AMPL~\cite{AMPL} and the finite-dimensional interior-point optimization software Ipopt\cite{WacBie2006} to solve the Euler discretization of Problem~(NCL).  Although these software are designed to solve smooth (or differentiable) problems, to our pleasant surprise, they serve the purpose of getting reasonably good solutions to our otherwise nonsmooth problem.

In each scenario, we verify the necessary conditions of optimality.  Although this does not provide (of course) a certificate of optimality, it checks that what we get here are at least critical solutions.  Finally, in Section~\ref{sec:conclusion} we provide some concluding remarks, as well as directions for future research.

\section{Connectivity of a Dynamical Network of Three Nodes}
\label{sec:NCL}

\begin{figure}[t!]
\centering
\psfragscanon
\psfrag{x1y1}{\small\hspace{-7mm}$(x_1(t),y_1(t),z_1(t))$}
\psfrag{x2y2}{\small\hspace{-37mm} $(x_2(t),y_2(t),z_2(t))$}
\psfrag{xy}{\small\hspace{-1mm}$(x(t),y(t),\zb)$}
\psfrag{Ground1}[c][c]{\hspace{20mm}\small{Ground node 1}}
\psfrag{Ground2}{\hspace{3mm}\small Ground node 2}
\psfrag{UAV}{\hspace{2mm}\small UAV}
\psfrag{s01}{\hspace{14mm}\small$s_{01}$}
\psfrag{s02}{\hspace{-2mm}\small$s_{02}$}
\psfrag{s12}{\small$s_{12}$}
\includegraphics[width=0.60\textwidth]{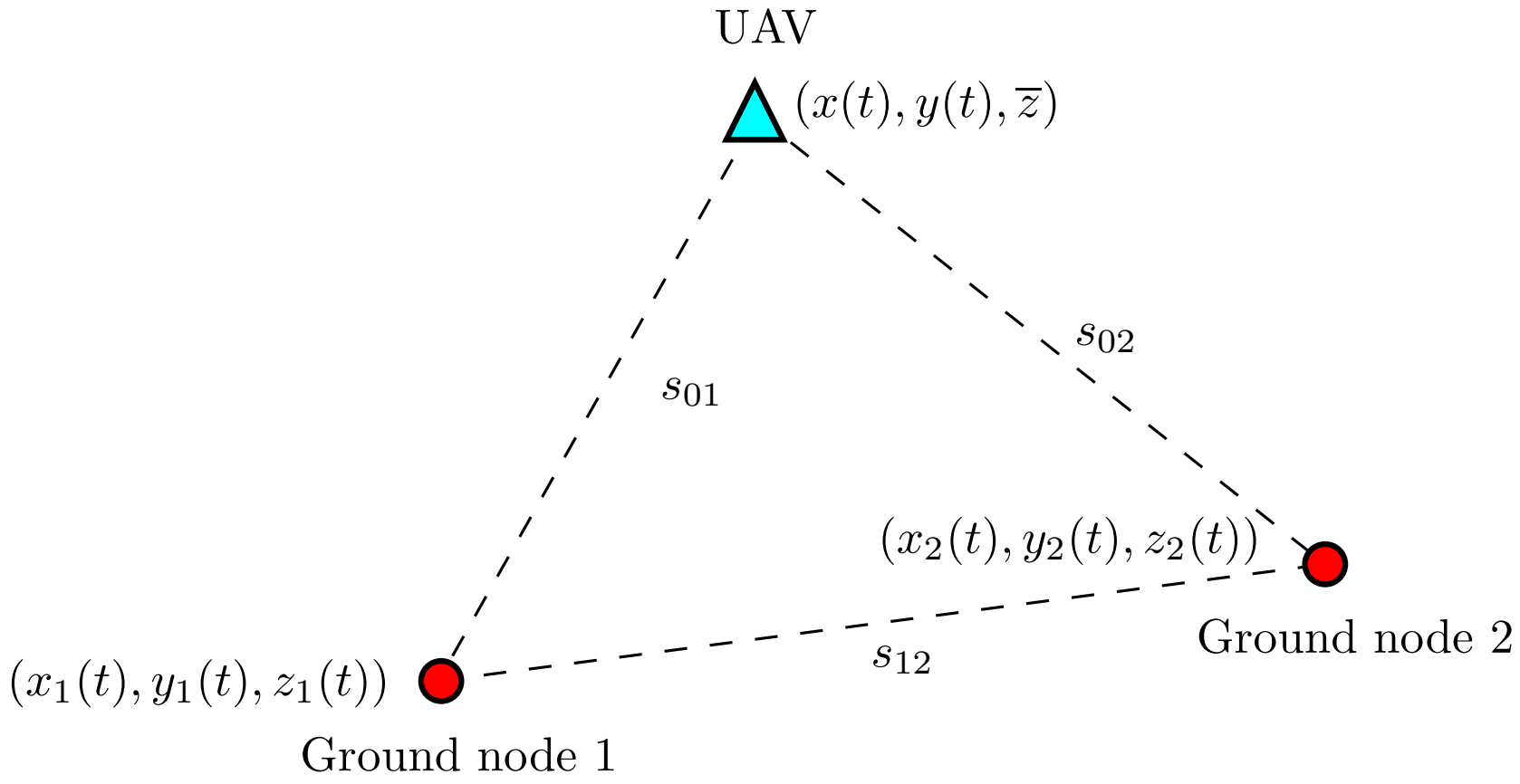}
\caption{\small\sf A network with two ground nodes and a UAV}
\label{fig:network}
\end{figure}

Consider a network of three nodes $\{N_0,N_1,N_2\}$, where the node $N_0$, represented by a (blue) triangle in Figure~\ref{fig:network}, is a UAV flying at constant altitude $\zb$, and $N_1$ and $N_2$, represented by (red) circles, are mobile nodes on the ground. The aim is to maintain the ground nodes connected at all times, through the UAV. 

Denote by  $(x(\cdot),y(\cdot),z(\cdot)):[0,\infty)\to \dR^3$ the function that represents the position of the UAV as a function of time $t$, where $z(t) = \zb$ for all $t$.  Similarly, the functions $(x_i(\cdot),y_i(\cdot),z_i(\cdot)):[0,\infty)\to \dR^3$ for $i=1,2$ represent the position of the two ground nodes as a function of time. Then, the vectors  $(x(t),y(t),\zb$) and $(x_i(t),y_i(t),z_i(t))$, $i = 1,2$, indicate the positions in $\dR^3$ at time~$t\ge 0$.

We associate connectivity with the distance between the nodes: the shorter the distance between the nodes, the better the connectivity level between them. 
 
We assume that the positions of the ground nodes $N_1$ and $N_2$ at any instant $t$ are known. Hence, the distance between each ground node and the UAV is a function of the (unknown) position of the UAV.

Given two points $A:=(a,b,c)\in\dR^3$ and $A':=(a',b',c')\in\dR^3$, denote by $d(A,A')$ the distance between them, which is defined as 
\[
d(A,A'):=\sqrt{(a-a')^2+(b-b')^2+(c-c')^2}\,.
\]
Denote by $s_{ij}$ the distance between node $i$ and node $j$, $i,j=0,1,2$, where the index $i=0$ corresponds to the UAV. Using the definitions and the assumptions made, the following can be written.
\begin{subequations}
\begin{eqnarray}
s_{01}^2(x(t),y(t),t) &:=& (x(t) - x_1(t))^2 + (y(t) - y_1(t))^2 + (\zb - z_1(t))^2 =d(N_0,N_1)^2, \label{eq:s01} \\[1mm]
s_{02}^2(x(t),y(t),t) &:=& (x(t) - x_2(t))^2 + (y(t) - y_2(t))^2 + (\zb - z_2(t))^2 =d(N_0,N_2)^2, \label{eq:s02} \\[1mm]
s_{12}^2(t) &:=& (x_1(t) - x_2(t))^2 + (y_1(t) - y_2(t))^2+ (z_1(t) - z_2(t))^2=d(N_1,N_2)^2. \label{eq:s12} 
\end{eqnarray}
\end{subequations}

In the connected network of the three nodes, we assume that the ``weakest link'' is  the longest edge. If this edge is removed, the network is left with only two links and is still connected. This two-link network is {\em minimally (or critically) connected} because if another edge is deleted, the network is not connected anymore.

\begin{figure}[t!]
\centering
\psfragscanon
\psfrag{s01}{$s_{01}$}
\psfrag{s02}{$s_{02}$}
\psfrag{s12}{$s_{12}$}
\psfrag{NCL1}{\small{ (a) NCL} $\sim\dfrac{1}{\max\{s_{01},s_{02}\}}$}
\psfrag{NCL2}{\small{ (b) NCL} $\sim\dfrac{1}{\max\{s_{02},s_{12}\}}$}
\psfrag{NCL3}{\small{ (c) NCL} $\sim\dfrac{1}{\max\{s_{01},s_{12}\}}$}
\psfrag{p}{$p\ge 2$}
\fbox{\includegraphics[width=0.95\textwidth]{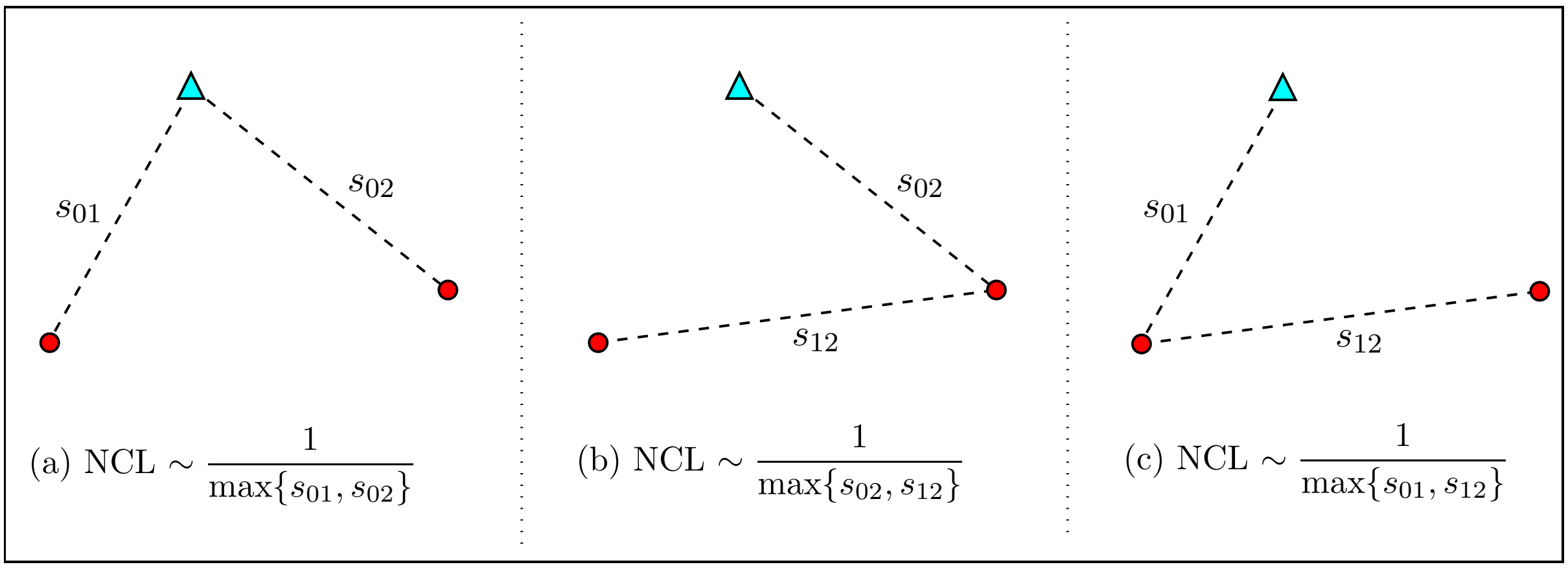}}
\caption{\small\sf A measure of NCL.}
\label{Fig 3}
\end{figure}

For our three-node network, there are three possible configurations, which are depicted in Figure~\ref{Fig 3}.  In Figure~\ref{Fig 3}(a), the UAV is connected to each node, and in Figures~\ref{Fig 3}(b) and \ref{Fig 3}(c), the ground nodes are connected and only one of the ground nodes is connected to the UAV.  In each of these three configurations, the {\em network connection level} (NCL) is inversely proportional to a measure of the maximum of the lengths of the two depicted links. In other words, the shorter the link corresponding to the second largest distance, the better the connection level of the network.

For the network given in~Figure~\ref{Fig 3}, we next obtain a single unifying expression for the NCL, which reduces to the expressions (a)--(c) in Figure~\ref{Fig 3} for the corresponding configurations. 
\begin{proposition}[A Measure of NCL]  \label{prop:NCL}
Consider the expressions for the NCL of the network configurations described in Figure~\ref{Fig 3}.  A (unified) measure of the NCL for the network given in Figure~\ref{Fig 3} can be expressed as
\begin{equation}\label{def:NCL}
\mbox{NCL} \sim \dfrac{1}{\max\big\{\min\{s_{01},s_{02}\},\min\{s_{01},s_{12}\},\min\{s_{02},s_{12}\}\big\}}\,.
\end{equation}  
\end{proposition}
\begin{proof}
In the configuration in Figure~\ref{Fig 3}(a), $s_{12}$ is the largest distance, and this implies that $\min\{s_{01},s_{12}\}=s_{01}$ and $\min\{s_{02},s_{12}\}= s_{02}$. Using also the straightforward fact that $\max\{a,b\} =\max\big\{\min\{a,b\},a,b\big\}$ for every $a,b\in \dR$,  we obtain\\[2mm]
\[
\begin{array}{rcl}
1/\mbox{NCL} & \sim & \max\{s_{01},s_{02}\} =\max\big\{\min\{s_{01},s_{02}\},s_{01},s_{02}\big\}\\
&&\\
& = & \max\big\{\min\{s_{01},s_{02}\},\min\{s_{01},s_{12}\},\min\{s_{02},s_{12}\}\big\},
\end{array}
\]
where we used the fact that $\mbox{NCL} \sim 1/\max\{s_{01},s_{02}\}$ in configuration (a).  Using a similar argument for configurations (b) and (c), we obtain:
\[
\begin{array}{rcl}
1/\mbox{NCL} & \sim & \max\{s_{02},s_{12}\} = \max\big\{\min\{s_{02},s_{12}\},\min\{s_{01},s_{12}\},\min\{s_{01},s_{02}\}\big\},
\end{array}
\]
and
\[
\begin{array}{rcl}
1/\mbox{NCL} & \sim &  \max\{s_{01},s_{12}\} = \max\big\{\min\{s_{01},s_{12}\},\min\{s_{02},s_{12}\},\min\{s_{01},s_{02}\}\big\}.
\end{array}
\]
Since  we obtain the same expression on the right hand side for the three configurations, we deduce~\eqref{def:NCL}.
\end{proof}

Hence, to maximize NCL, we minimize the denominator in~\eqref{def:NCL}. This denominator is a function of the position $(x,y)$ of the UAV (recall that the altitude $\zb$ of the UAV is assumed to be constant), as well as a function of time.  Consequently, we introduce the function $\varphi:\dR^2\times[0,t_f]\to \dR_{+}:=[0,\infty)$ as
\begin{eqnarray}
\varphi(x,y,t):= & \nonumber \\
  &\hspace{-15mm} \max\bigg\{\min\left\{s_{01}^2(x,y,t),s_{02}^2(x,y,t)\right\}, \min\left\{s_{01}^2(x,y,t),s_{12}^2(t)\right\}, \min\left\{s_{02}^2(x,y,t),s_{12}^2(t)\right\}\bigg\}. \label{fun:phi}
\end{eqnarray}
\begin{remark}[Function \boldmath{$\varphi$}] \label{fi} \rm
We note that the function $\varphi$ in~\eqref{fun:phi} is continuous, nonconvex, nonsmooth, and nonnegative. In fact, $\varphi$ is locally Lipschitz everywhere, because local Lipschitzianity is preserved by taking $\max$ and $\min$. 
\proofbox
\end{remark}

Before we state the detailed optimization model, the function $\varphi$ can be re-written in a slightly {\em more explicit} form, by using the interpretation that $\varphi$ is the squared second largest distance, as follows.  For simplicity of appearance, we omit the argument $(x,y,t)$ in the conditional expressions of $s_{01}$, $s_{02}$ and $s_{12}$.
\begin{equation}  \label{eqn:phi_explicit}
\varphi(x,y,t) = \left\{\begin{array}{rl}
s_{01}^2(x,y,t)\,, &\ \ \mbox{if\ \ } s_{12}\le s_{01}\le s_{02}\ \mbox{ or }\ s_{02}\le s_{01}\le s_{12}\,, \\[1mm]
s_{02}^2(x,y,t)\,, &\ \ \mbox{if\ \ } s_{12}\le s_{02} < s_{01}\ \mbox{ or }\ s_{01} < s_{02}\le s_{12}\,, \\[1mm]
s_{12}^2(x,y,t)\,, &\ \ \mbox{if\ \ } s_{01} < s_{12} < s_{02}\ \mbox{ or }\ s_{02} < s_{12} < s_{01}\,.
\end{array} \right.
\end{equation}
The function $\varphi$ in this form will be useful when writing the  differential equations for the so-called adjoint variables which are to be defined in Section~\ref{sec:max_principle}.

\section{Optimal Control Maximizing Connectivity}
\label{sec:opt_control}

We combine the function $\varphi$ given in \eqref{fun:phi}, with the constraints of the dynamical system to obtain our optimization model, which uses as objective functional the $L^1$-norm of $\varphi$\,:
\[
\mbox{(NCL)}\left\{\begin{array}{rll}
\ds\min_{u,v} &\ \ds\int_0^{t_f} \varphi(x(t),y(t),t)\,dt \\[4mm]
\mbox{s.t.\ \ } 
  &\ \dot{x}(t) = v(t)\,\cos\theta(t)\,, & x(0) = x_0\,,\ x(t_f) = x_f\,, \\[1mm]
  &\ \dot{y}(t) = v(t)\,\sin\theta(t)\,, & y(0) = y_0\,,\ y(t_f) = y_f\,, \ \  v_{\min}\le v(t)\le v_{\max}\,, \\[1mm]
  &\ \dot{\theta}(t) = u(t)\,, & \theta(0) = \theta_0\,,\ \theta(t_f) = \theta_f\,, \ \  u_{\min}\le u(t)\le u_{\max}\,,
\end{array}\right.
\]
for a.e.\ $t\in[0,t_f]$, where $\dot{x} := dx/dt$, etc. The terminal time $t_f$ can be fixed or free.  The planar coordinates of the UAV are given by $(x(t),y(t))$, and its  orientation (i.e., the angle it makes with the horizontal line) by $\theta(t)$.  In Problem~(NCL), $v_{\min}$ and $v_{\max}$ are the lower and upper bounds imposed on the linear velocity $v(t)$ of the UAV, and $u_{\min}$ and $u_{\max}$ are the lower and upper bounds imposed on the angular velocity $u(t) = \dot\theta(t)$.  We note that Problem~(NCL) is an {\em optimal control problem} in standard form: $x(t)$, $y(t)$ and $\theta(t)$ are called the {\em state variables} and $u(t)$ and $v(t)$ the {\em control variables}.  By Remark~\ref{fi}, Problem~(NCL) is nonsmooth, nonconvex, and infinite dimensional.

\subsection{Optimality conditions for Problem~(NCL)}
\label{sec:max_principle}

In what follows, we will derive the necessary conditions of optimality for  the nonsmooth optimal control problem~(NCL), using the {\em maximum principle}.  Various forms of the maximum principle for {\em nonsmooth} optimal control problems and their proofs can be found in a number of reference books -- see, for example, \cite[Theorem~22.26]{Clarke2013} and \cite[Theorem~6.4.1]{Vinter2000}. For a detailed review on the maximum principle for {nonsmooth} optimal control problems, the reader is referred to \cite[Section 6.5.2]{Mordukhovich2006}.

\begin{remark}[Applicability of a Nonsmooth Maximum Principle] \rm
The maximum principle we use for (NCL) is stated in~\cite[Theorem~22.26]{Clarke2013}, which addresses the case of a nonsmooth objective functional. Denote by $f$ the right hand side of the dynamics in Problem~(NCL). That is, we have
\[
f((x,y,\theta),(v,u),t) := (v(t) \cos\theta(t),v(t) \sin\theta(t),u(t))\,,
\]
where $(x,y,\theta)$ and $(v,u)$ belong to suitable spaces. To address the nonsmooth case,  \cite[Theorem~22.26]{Clarke2013} imposes (Lebesgue) measurability assumptions on $\varphi$ and $f$. It also requires a Lipschitz condition for these functions (see~\cite[Hypothesis~22.25]{Clarke2013}). 
In our analysis, we assume that the controls $u,v$ are piecewise continuous, with only a finite number of finite jump type discontinuities in $[0,t_f]$ (namely, each jump is also finite).  With this assumption, $f$ is piecewise continuous and hence satisfies the basic measurability assumption in~\cite[Theorem~22.26]{Clarke2013}. The same can be said about $\varphi$, because $\varphi$  is locally Lipschitz everywhere (see Remark \ref{fi}), and hence Lebesgue measurable. To complete all the assumptions, it suffices to show that $f(\cdot,(v,u),t)$ is Lipschitz for every fixed $(v,u)$ and $t$. Indeed, note that
\begin{eqnarray*}
\|f((x,y,\theta),(v,u),t)-f((x',y',\theta'),(v,u),t)\|_1 
    &=& |v(t)|\,( |\cos{\theta}-\cos{\theta'}| + |\sin{\theta}-\sin{\theta'}|)  \\
    &\le& 2|v(t)| \, |\theta-\theta'|\\
    &\le & 2|v(t)|\, \|(x,y,\theta)-(x',y',\theta')\|_1,
\end{eqnarray*}
where we used the mean value theorem in the first inequality. Using the piecewise continuity assumption on $v$, we deduce that there exists $K_0>0$ such that $2|v(t)|\le K_0$ for every $t\in [0,t_f]$. Altogether, we obtain
 \[
\|f((x,y,\theta),(v,u),t)-f((x',y',\theta'),(v,u),t)\|_1 \le K_0\, \|(x,y,\theta)-(x',y',\theta')\|_1.
\]
This fact, together with the local Lipschitzianity of $\varphi$, implies \cite[Hypothesis~22.25]{Clarke2013}). Hence, \cite[Theorem~22.26]{Clarke2013} can be applied to Problem~(NCL).
\endproof
\end{remark}

Before we apply the maximum principle in~\cite[Theorem~22.26]{Clarke2013} to Problem~(NCL) and elaborate further on the ensuing results, we define the {\em Hamiltonian function} $H:\dR^3 \times \dR^2 \times \dR^3 \times [0,t_f]\to \dR$ for Problem~(NCL) as
\begin{equation}  \label{Hamiltonian}
H((x,y,\theta),(v,u),(\lambda_1,\lambda_2,\lambda_3),t) :=  \lambda_0\,\varphi(x,y,t) + \lambda_1\,v\,\cos\theta + \lambda_2\,v\,\sin\theta + \lambda_3\,u\,,
\end{equation}
where the functions $\lambda_1,\lambda_2,\lambda_3 : [0,t_f]\to\dR$ are called the {\em adjoint variables} (or {\em costates}) and $\lambda_0 \ge 0$ is a constant.  In~\eqref{Hamiltonian}, the dependence of the variables on $t$ is not shown for clarity of appearance, as often done in the optimal control literature.  Optimal control problems with $\lambda_0 = 0$ as part of their solutions are referred to as {\em abnormal}, as are their solutions, as the maximum principle alone is no longer sufficiently informative. In what follows, we will assume that our problem is {\em normal}, i.e., $\lambda_0 > 0$, and so we set $\lambda_0 = 1$ without loss of generality.  For convenience, we define the short-hand notation
\[
H[t] := H((x(t),y(t),\theta(t)),(v(t),u(t)),(\lambda_1(t),\lambda_2(t),\lambda_3(t)),t)\,.
\]
The adjoint variables are required to satisfy the following inclusions.
\[
-\dot{\lambda}_1(t) \in \partial_x\,H[t]\,,\quad\
-\dot{\lambda}_2(t) \in \partial_y\,H[t]\,,\quad\
-\dot{\lambda}_3(t) \in \partial_{\theta}\,H[t]\,.
\]
Note that $\partial_x\,H[t] = \partial_x\,\varphi(x(t),y(t),t)$ and $\partial_y\,H[t] = \partial_y\,\varphi(x(t),y(t),t)$. Following  \cite[Theorem~22.26]{Clarke2013}, at points where $\varphi$ 
is not differentiable, these partial derivatives are understood as {\em Clarke subdifferentials} (see \cite[Chapter 2]{Clarke1990}, where these generalized derivatives are defined, as well as \cite[Commentaries to chapters 8 and 9]{RockafellarWets}, where these derivatives and further discussed). Then, using~\eqref{eqn:phi_explicit}, \eqref{eq:s01}--\eqref{eq:s12}, and the fact that $\partial_{\theta}\,\varphi(x(t),y(t),t) = 0$, one gets
\begin{subequations}
\begin{eqnarray}
\dot{\lambda}_1(t) &=& \left\{\begin{array}{rl}
-2\,(x(t) - x_1(t))\,, &\ \ \mbox{if\ \ } s_{12}< s_{01}< s_{02}\ \mbox{ or }\ s_{02}< s_{01}< s_{12}\,, \\[1mm]
-2\,(x(t) - x_2(t))\,, &\ \ \mbox{if\ \ } s_{12}< s_{02} < s_{01}\ \mbox{ or }\ s_{01} < s_{02}< s_{12}\,, \\[1mm]
0\,, &\ \ \mbox{if\ \ } s_{01} < s_{12} < s_{02}\ \mbox{ or }\ s_{02} < s_{12} < s_{01}\,,
\end{array} \right. \label{eq:lambda1} \\[1mm]
\dot{\lambda}_2(t) &=& \left\{\begin{array}{rl}
-2\,(y(t) - y_1(t))\,, &\ \ \mbox{if\ \ } s_{12}< s_{01}< s_{02}\ \mbox{ or }\ s_{02}< s_{01}< s_{12}\,, \\[1mm]
-2\,(y(t) - y_2(t))\,, &\ \ \mbox{if\ \ } s_{12}< s_{02} < s_{01}\ \mbox{ or }\ s_{01} < s_{02}< s_{12}\,, \\[1mm]
0\,, &\ \ \mbox{if\ \ } s_{01} < s_{12} < s_{02}\ \mbox{ or }\ s_{02} < s_{12} < s_{01}\,,
\end{array} \right. \label{eq:lambda2} \\[1mm]
\dot{\lambda}_3(t) &=& v(t)\left(\lambda_1(t)\,\sin\theta(t) - \lambda_2(t)\,\cos\theta(t)\right)\,,  \label{eq:lambda3}
\end{eqnarray}
\end{subequations}
for a.e.\ $t\in[0,t_f]$.

\begin{remark}[Planar Regions and the Clarke Subdifferential] \rm \label{rem:Clarke}
The regions considered in each case of~\eqref{eq:lambda1}--\eqref{eq:lambda2} are open sets on which $\varphi$ is differentiable, and hence the Clarke subdifferential coincides with the usual partial derivative on those sets.  Due to the particular structure of the function $\varphi$, the regions where two or more of the functions $\{s_{01},s_{02},s_{12}\}$ coincide in \eqref{eq:lambda1}--\eqref{eq:lambda2} have Lebesgue measure zero and contain all points where $\varphi$ is non-differentiable. In this situation, we can use the {\em gradient formula} (see \cite[Theorem 10.27]{Clarke2013}) to compute the Clarke subdifferential at each of the boundary points of the open regions in \eqref{eq:lambda1}--\eqref{eq:lambda2}. The gradient formula states that, at each of point of non-differentiability, the Clarke subdifferential is the convex hull of the gradients of each of the functions that coincide. In Section~\ref{sec:planar_regions}, we indicate the regions of non-differentiability of $\varphi$ for Scenarios 1 and 2 in the numerical experiments. Also in Section~\ref{sec:planar_regions}, we illustrate the use of the gradient formula at some of the points where $\varphi$ is not differentiable.
\endproof
\end{remark}

\noindent{\bf Maximum Principle~\cite[Theorem~22.26]{Clarke2013}.}\ \  Suppose that the $5$-tuple
\[
((x,y,\theta),(v,u))\in W^{1,\infty}([0,t_f];\dR^3) \times L^\infty([0,t_f];\dR^2)
\]
is optimal for Problem~(NCL).  Then there exists a continuous adjoint variable vector\linebreak $\lambda\in W^{1,\infty}([0,t_f];\dR^3)$, with $\lambda(t) := (\lambda_1(t),\lambda_2(t),\lambda_3(t))$, which solves~\eqref{eq:lambda1}--\eqref{eq:lambda3}, such that, for a.e.\ $t\in[0,t_f]$,
\begin{subequations}
\begin{eqnarray}  \label{opt_v}
	v(t) &=& \argmin_{w\in[v_{\min}, v_{\max}]} H((x(t),y(t),\theta(t)),(w,u(t)),\lambda(t),t)\,, \nonumber \\
    &=& \argmin_{w\in[v_{\min}, v_{\max}]} (\lambda_1(t)\,\sin\theta(t) + \lambda_2(t)\,\cos\theta(t))\,w\,,
\end{eqnarray}
and
\begin{eqnarray}  \label{opt_u}
	u(t) &=& \argmin_{w\in[u_{\min}, u_{\max}]} H((x(t),y(t),\theta(t)),(v(t),w),\lambda(t),t)\,, \nonumber \\
    &=& \argmin_{w\in[u_{\min}, u_{\max}]} \lambda_3(t)\,w\,.
\end{eqnarray}
\end{subequations}
Define the {\em switching functions} $\sigma_v := \lambda_1\,\cos\theta + \lambda_2\,\sin\theta$ and $\sigma_u := \lambda_3$.  The optimal controls given in~\eqref{opt_v} and \eqref{opt_u} can then be written as the following conditional expressions.
\begin{subequations}
\begin{equation}  \label{eq:opt_v}
v(t) = \left\{\begin{array}{rl}
v_{\min}\,, &\ \ \mbox{if\ \ } \sigma_v(t) > 0\,, \\[1mm]
v_{\max}\,, &\ \ \mbox{if\ \ } \sigma_v(t) < 0\,, \\[1mm]
\mbox{undetermined}\,, &\ \ \mbox{if\ \ } \sigma_v(t) = 0\,,
\end{array} \right.
\end{equation}
and
\begin{equation}  \label{eq:opt_u}
u(t) = \left\{\begin{array}{rl}
u_{\min}\,, &\ \ \mbox{if\ \ } \sigma_u(t) > 0\,, \\[1mm]
u_{\max}\,, &\ \ \mbox{if\ \ } \sigma_u(t) < 0\,, \\[1mm]
\mbox{undetermined}\,, &\ \ \mbox{if\ \ } \sigma_u(t) = 0\,,
\end{array} \right.
\end{equation}   
\end{subequations}
for a.e.\ $t\in[0,t_f]$.

\subsection{Bang--bang and singular types of optimal control}
\label{sec:bang_singular}

Assume that $\sigma_v(t)=0$ in~\eqref{eq:opt_v} for $t \in [\zeta_1,\zeta_2]\subset [0,t_f]$, where $\zeta_1<\zeta_2$. In this situation, \eqref{opt_v} does not provide any further information and the optimal control $v(t)$ is said to be of {\em singular} type over $[\zeta_1,\zeta_2]$.  Otherwise, i.e., if $\sigma_v(t)\neq 0$ for a.e.\ $t\in[\zeta_1,\zeta_2]$, the optimal control $v(t)$ is said to be {\em nonsingular} over the same subinterval.  It should be noted that, if $\sigma_v(\tau)=0$ only at an isolated point $\tau$, the optimal control at this isolated point can be conveniently chosen as $v(\tau) = v_{\min}$ or $v(\tau) = v_{\max}$.  Therefore, if the optimal control $v(t)$ is nonsingular, it will take on the value $v_{\min}$ or $v_{\max}$, the bounds imposed on the control variable.  In this case, the optimal control $v(t)$ is said to be of {\em bang--bang} type.  The same terminology applies to optimal control $u(t)$, this time using \eqref{opt_u} and \eqref{eq:opt_u}.

Define the {\em second largest distance function} as $S(t) := \sqrt{\varphi(x(t),y(t),t)}$.  Then the cases in the ODEs in \eqref{eq:lambda1}--\eqref{eq:lambda2} can be written for the respective cases where $S(t) = s_{01}(x(t),y(t),t)$, $S(t) = s_{02}(x(t),y(t),t)$ and $S(t) = s_{12}(x(t),y(t),t)$.  This definition will be useful in the proof of the following proposition, where we provide an expression for the case where the optimal control $u$ is of singular type.

\begin{proposition}[Singular optimal control \boldmath{$u$}] \label{prop:u_sing}
Suppose that the optimal control $u$ is of singular type, but the optimal control $v$ is not, over a nontrivial subinterval $[\zeta_1,\zeta_2]$ of $[0,t_f]$.  Also, assume that $v_{\min} > 0$.  Then
\begin{equation}  \label{eq:u_sing}
u(t) = \left\{\begin{array}{rl}
\ds\frac{2\,((y(t) - y_1(t))\,\cos\theta(t) - (x(t) - x_1(t))\,\sin\theta(t))}{\lambda_1(t)\,\cos\theta(t) + \lambda_2(t)\,\sin\theta(t)}\,, &\ \mbox{if\ } S(t) = s_{01}(x(t),y(t),t)\,, \\[4mm]
\ds\frac{2\,((y(t) - y_2(t))\,\cos\theta(t) - (x(t) - x_2(t))\,\sin\theta(t))}{\lambda_1(t)\,\cos\theta(t) + \lambda_2(t)\,\sin\theta(t)}\,, &\ \mbox{if\ } S(t) = s_{02}(x(t),y(t),t)\,, \\[4mm]
0\,, &\ \mbox{if\ } S(t) = s_{12}(x(t),y(t),t)\,,
\end{array} \right.
\end{equation}
for a.e. $t\in [\zeta_1,\zeta_2]$.
\end{proposition}
\begin{proof}
Suppose that $u$ is of singular type over $[\zeta_1,\zeta_2]\subset[0,t_f]$.  Then in the  singular interval $[\zeta_1,\zeta_2]$ we have $\sigma_u(t) = \lambda_3(t) = 0$ and so $\dot{\sigma}_u(t) = \dot{\lambda}_3(t) = 0$, i.e., using \eqref{eq:lambda3}, 
\[
v(t)\left(\lambda_1(t)\,\sin\theta(t) - \lambda_2(t)\,\cos\theta(t)\right) = 0,
\]
for $t\in [\zeta_1,\zeta_2]$.  Since it is assumed that $v$ is not singular over the same interval, $v(t)\in\{v_{\min}, v_{\max}\}$. Since $v_{\min} > 0$, we must have $v(t)\neq 0$ for  $t\in [\zeta_1,\zeta_2]$.  Therefore, 
\begin{equation} \label{def:mu}
\mu(t) := \lambda_1(t)\,\sin\theta(t) - \lambda_2(t)\,\cos\theta(t) = 0\,,
\end{equation}
over $[\zeta_1,\zeta_2]$.  Clearly,
\begin{equation} \label{eq:mu_dot}
\dot{\mu}(t) = \dot{\lambda}_1(t)\,\sin\theta(t) - 
\dot{\lambda}_2(t)\,\cos\theta(t) + 
\lambda_1(t)\,\dot{\theta}(t)\,\cos\theta(t) +
\lambda_2(t)\,\dot{\theta}(t)\,\sin\theta(t) = 0\,,
\end{equation}
over the same interval.  Substituting $\dot{\theta}(t) = u(t)$ in~\eqref{eq:mu_dot} and rearranging yields
\[
u(t) = \frac{\dot{\lambda}_1(t)\,\sin\theta(t) - 
\dot{\lambda}_2(t)\,\cos\theta(t)} 
{\lambda_1(t)\,\cos\theta(t) + \lambda_2(t)\,\sin\theta(t)}\,,
\]
where $\lambda_1(t)\,\cos\theta(t) + \lambda_2(t)\,\sin\theta(t) = \sigma_v(t) \neq 0$ for a.e. $t\in [\zeta_1,\zeta_2]$, by the assumption of the proposition (namely, that $v$ is not singular).  Finally, substitutions of $\dot{\lambda}_1(t)$ and $\dot{\lambda}_2(t)$ from \eqref{eq:lambda1}--\eqref{eq:lambda2} result in the expression in~\eqref{eq:u_sing}.
\end{proof}

\begin{remark}[Singular Control Over Different Planar Regions] \rm
In Proposition~\ref{prop:u_sing}, the singular control $u(t)$ can have up to three case-by-case expressions in a single singular interval depending on the $xy$-regions defined by the second largest distance being $s_{01}$, $s_{02}$ or $s_{12}$.  These planar regions will be elaborated later in Section~\ref{sec:planar_regions}, and exemplified and visualized in the numerical experiments under Scenarios~1 and 2.
\endproof
\end{remark}

If $u$ is of singular type, the expression~\eqref{eq:u_sing} for $u(t)$ given in Proposition~\ref{prop:u_sing} is only a {\em candidate} for an optimal $u$.  In such a case, a higher-order necessary condition of optimality for the singular control candidate, called the {\em generalized Legendre--Clebsch condition} (GLC), can be checked (see, e.g. \cite{BelJac1975, SchLed2012}):
\begin{equation}  \label{GLC}
(-1)^k \frac{\partial}{\partial u}\, \frac{d^{2k}}{dt^{2k}} H_u[t] \ge 0\,,
\end{equation}
for all $t\in[\zeta_1,\zeta_2]$, where $H_u := \partial H / \partial u$, $2k$ is the number of times $H_u$ is differentiated w.r.t.\ $t$ until the control $u$ appears for the first time, $k$ being referred to as the {\em order of the singular control} or the {\em order of singularity}.  The inequality in~\eqref{GLC} is also known as the Kelley condition, dating back to the 1960s when it was first conceived.

\begin{proposition}[Order of Singularity of \boldmath{$u$} and GLC] \label{prop:GLC}
Suppose that the optimal control $u$ is of singular type, but the optimal control $v$ is not, over a nontrivial subinterval $[\zeta_1,\zeta_2]$ of $[0,t_f]$.  Furthermore, assume that $v_{\min} > 0$. Then the singular control $u(t)$, given by \eqref{eq:u_sing}, is of order one (i.e., $k = 1$) and satisfies the generalized Legendre–Clebsch condition.
\end{proposition}
\begin{proof}
Recall the definition of $\mu$ in~\eqref{def:mu}. One has
\[
\frac{d}{dt} H_u[t] = \mu(t)\quad\mbox{and}\quad
\frac{d^{2}}{dt^{2}} H_u[t] = \dot{\mu}(t)\,,
\]
where $\dot{\mu}(t)$ is given by~\eqref{eq:mu_dot}.  Since $\dot{\theta}(t) = u(t)$ in the expression for $\dot{\mu}(t)$, one can clearly see that $k=1$ is the order of singularity for the control $u$.  Then one gets
\begin{equation}
\frac{\partial}{\partial u}\, \frac{d^{2}}{dt^{2}} H_u[t] = \lambda_1(t)\,\cos\theta(t) + \lambda_2(t)\,\sin\theta(t) = \sigma_v(t)\,,
\end{equation}
and the GLC in \eqref{GLC} is reduced to the condition that
\[
\sigma_v(t) < 0\,,
\]
also using the assumption that $v$ is not singular, i.e., $\sigma_v(t) \neq 0$.  Now, since $u$ is singular, substituting $\lambda_3(t) = 0$, the Hamiltonian becomes
\[
H[t] :=  \varphi(x(t),y(t),t) + v(t)\,\sigma_v(t)\,.
\]
Since, by the assumption of the proposition, $v(t)\in\{v_{\min}, v_{\max}\}$, with $v_{\min} > 0$, and so $v(t) > 0$ over $[\zeta_1,\zeta_2]$, one must have $\sigma_v(t) < 0$ over $[\zeta_1,\zeta_2]$ in order to minimize the Hamiltonian.  This completes the proof.
\end{proof}

\newpage
\begin{remark}[Singularity of \boldmath{$u$} and Chattering Arcs] \rm 
Some optimal control problems can produce chattering, in other words, optimal control with infinitely many switchings -- see Fuller’s phenomenon that is reviewed in~\cite{Borisov2000}.  In~\cite{KayNoaSch2026a}, where the state equations in the optimal control are ``similar'' to those in Problem~(NCL), numerical evidence of chattering arcs is presented.  The main reason for which chattering occurs in~\cite{KayNoaSch2026a} is that a singular arc cannot be concatenated with bang arcs; also see~\cite[Remark~16]{KayNoaSch2026b}, and \cite{ChySusMauVos2004, ZhuTreCer2016}.  Clearly, chattering arcs are not a rare occurrence; so it is worth checking if chattering can be ruled out or if it is likely to occur.  In~\cite{KayNoaSch2026b}, where the optimal control problem studied is somewhat related to that studied in~\cite{KayNoaSch2026a}, the concepts of the order of singularity and GLC are utilized to rule out chattering using a result in~\cite{SchLed2012}; see \cite[Remark~15]{KayNoaSch2026b}. This is what we also do in the corollary below for Problem~(NCL).
\endproof
\end{remark}

\begin{corollary}[Nonoccurence of Chattering Arcs] \label{cor:no_chattering}
Suppose that the optimal control $u$ is of singular type, but the optimal control $v$ is not, over a nontrivial subinterval $[\zeta_1,\zeta_2]$ of $[0,t_f]$.  Furthermore, assume that $v_{\min} > 0$ and that the singular control $u$ is in $(u_{\min}, u_{\max})$.  Then chattering arcs, i.e., optimal arcs with infinitely many switchings, cannot occur in~$[\zeta_1,\zeta_2]$.
\end{corollary}
\begin{proof}
By Proposition~\ref{prop:GLC}, the order of singularity of the control $u$ is one, i.e., $k = 1$, as defined following~\eqref{GLC}.  Moreover, the GLC is strictly satisfied, i.e., in~\eqref{GLC}, the strict inequality holds. Suppose that the singular control $u(t) \in (u_{\min}, u_{\max})$. Then, by~\cite[Proposition 2.8.4]{SchLed2012}, the bang–singular and singular–bang concatenations of the arcs are allowed; in other words, switching from a bang arc to a singular arc or from a singular arc to a bang arc is allowed to occur, in line with the maximum principle. Therefore, chattering arcs cannot occur in the interval of concern.
\end{proof}

\subsection{Discretization}
\label{sec:discretization}

For computations, we consider discrete approximations of the functions appearing in Problem~(NCL) over the partition $0 = t_0 < t_1 < \ldots < t_N = t_f$ such that
\[
t_{i+1} = t_i + h\,,\ \ i = 0,1,\ldots,N-1\,,
\]
$h := t_f/N$ and $N$ is the number of subdivisions.  Let $u_i$ be an approximation of $u(t_i)$, i.e. $u_i\approx u(t_i)$, $i = 0,1,\ldots,N-1$. Similarly, $v_i\approx v(t_i)$, $i = 0,1,\ldots,N-1$, and $x_i\approx x(t_i)$, $y_i\approx y(t_i)$, and $\theta_i\approx\theta (t_i)$, $i = 0,1,\ldots,N$.  Euler discretization of Problem~(NCL) can then be written as follows.
\[
\mbox{(NCL)}_h\left\{\begin{array}{rll}
\ds\min &\ \ds h\,\sum_{i=0}^{N-1} \varphi(x_i,y_i,ih) \\[4mm]
\mbox{s.t.} &\ x_{i+1} = x_i + h\,v_i\,\cos\theta_i\,, &  \\[2mm]
  &\ y_{i+1} = y_i + h\,v_i\,\sin\theta_i\,, & v_{\min}\le v_i\le v_{\max}\,, \\[2mm]
  &\ \theta_{i+1} = \theta_i + h\,u_i\,, & u_{\min}\le u_i\le u_{\max}\,,\ \ i = 0,1,\ldots,N-1\,,
\end{array}\right.
\]
where we set $x_N = x_f$ and $y_N = y_f$, and $x_0$, $y_0$, $x_f$ and $y_f$, along with $u_{\min}$, $u_{\max}$, $v_{\min}$ and $v_{\max}$, are specified.  To the best of authors' knowledge, the convergence theory of discretization for the class of problems including Problem~(NCL), is not available in the literature.  However, for the interested reader, we point out the theory provided in~\cite[Theorems~6.4 and 6.13]{Mordukhovich2006}, where convergence of discretization of a class of nonsmooth optimal control problems is established.

\newpage
\section{Numerical Experiments}
\label{sec:numerical}

For a reasonably good approximation, the number of subdivisions $N$ is in general large; so the discretized problem~(NCL)$_h$ becomes a large-scale, finite-dimensional optimization problem.  In what follows, under three (tactical) scenarios we obtained practically acceptable solutions to Problem~(NCL)$_h$ by pairing the optimization modelling language AMPL~\cite{AMPL} (version 20260809) and the finite-dimensional interior-point optimization software Ipopt\cite{WacBie2006} (version 3.12.13).  This was quite surprising because the AMPL--Ipopt suite is normally suitable for differentiable problems.  On the other hand, it is well-known that differentiable solvers, e.g. the BFGS method, can be successfully implemented in getting at least a reasonably approximate solutions to nondifferentiable optimization problems; see, for example, \cite{LewOve2013}.

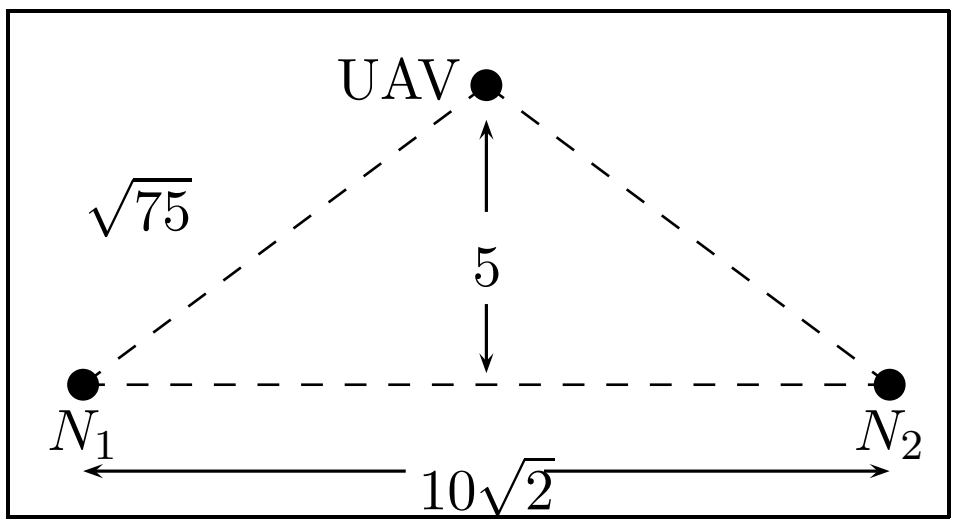
\begin{figure}[t!]
\psset{xunit=0.3in,yunit=0.3in,runit=0.3in,plotpoints=200,
       dash=4pt 4pt,linewidth=1.5pt,dotsep=4pt}  
       \begin{center}
\fbox{\begin{pspicture}(-.5,-1)(7.2,3.1)  
\uput{1ex}[200](3.5,2.8){UAV} 
\uput{1ex}[270](7,0){$N_2$} 
\uput{1ex}[270](0,0){$N_1$} 
\SpecialCoor
\psline[linestyle=dashed,linewidth=0.5pt](0,0)(7,0) 
\psline[linestyle=dashed,linewidth=0.5pt](0,0)(3.5,2.6) 
\uput{1.75ex}[270](!0.48 1.1 6.3 1 add ln mul){$\sqrt{75}$} 

\psline[linestyle=dashed,linewidth=0.5pt](3.5,2.6)(7,0)
  \psline[linewidth=0.6pt]{->}(3.5,1.5)(3.5,2.3)
   \psline[linewidth=0.6pt]{->}(3.5,.7)(3.5,0.1)
\uput{1.75ex}[270](!3.5 -0.2 3.5 -0.2 add ln mul){$10\sqrt{2}$} 
  \psline[linewidth=0.6pt]{->}(2.8,-0.75)(0,-0.75)
   \psline[linewidth=0.6pt]{->}(4,-0.75)(7,-0.75)
\uput{1.75ex}[265](!3.55 1 3.5 1.3 add ln mul){$5$} 
\def\x{0} 
\def\y{7}
 \qdisk(\x,\x){3pt} 
 \qdisk(\y,\x){3pt} 
 \qdisk(3.5,2.6){3pt} 
\end{pspicture} }
\end{center}
\vspace{2mm}
\caption{\small\sf Scenarios 1 and 2: two fixed nodes $N_1$ and $N_2$.}\label{L0}
\label{scenario_1_config}
\end{figure}

Scenarios 1 and 2 will consider the two fixed ground nodes $N_1$ and $N_2$ located at $(2,2,0)$ and $(12,12,0)$, respectively, so they are at $10\sqrt{2}\approx 14$ units from each other, as shown in Figures~\ref{scenario_1_config} and \ref{fig:regions}.  The fixed altitude of the UAV is taken to be $5$ units.

\subsection{Planar regions and the generalized subdifferentials at the boundaries}  \label{sec:planar_regions}

This section describes in detail how the cases in the definition of the function $\varphi$ partition the $xy$-plane into three regions in Scenarios 1 and 2.  This section also elaborates on the Clarke subdifferentials in the boundaries of these regions.

\begin{figure}[t!]
\centering
\includegraphics[width=0.45\textwidth]{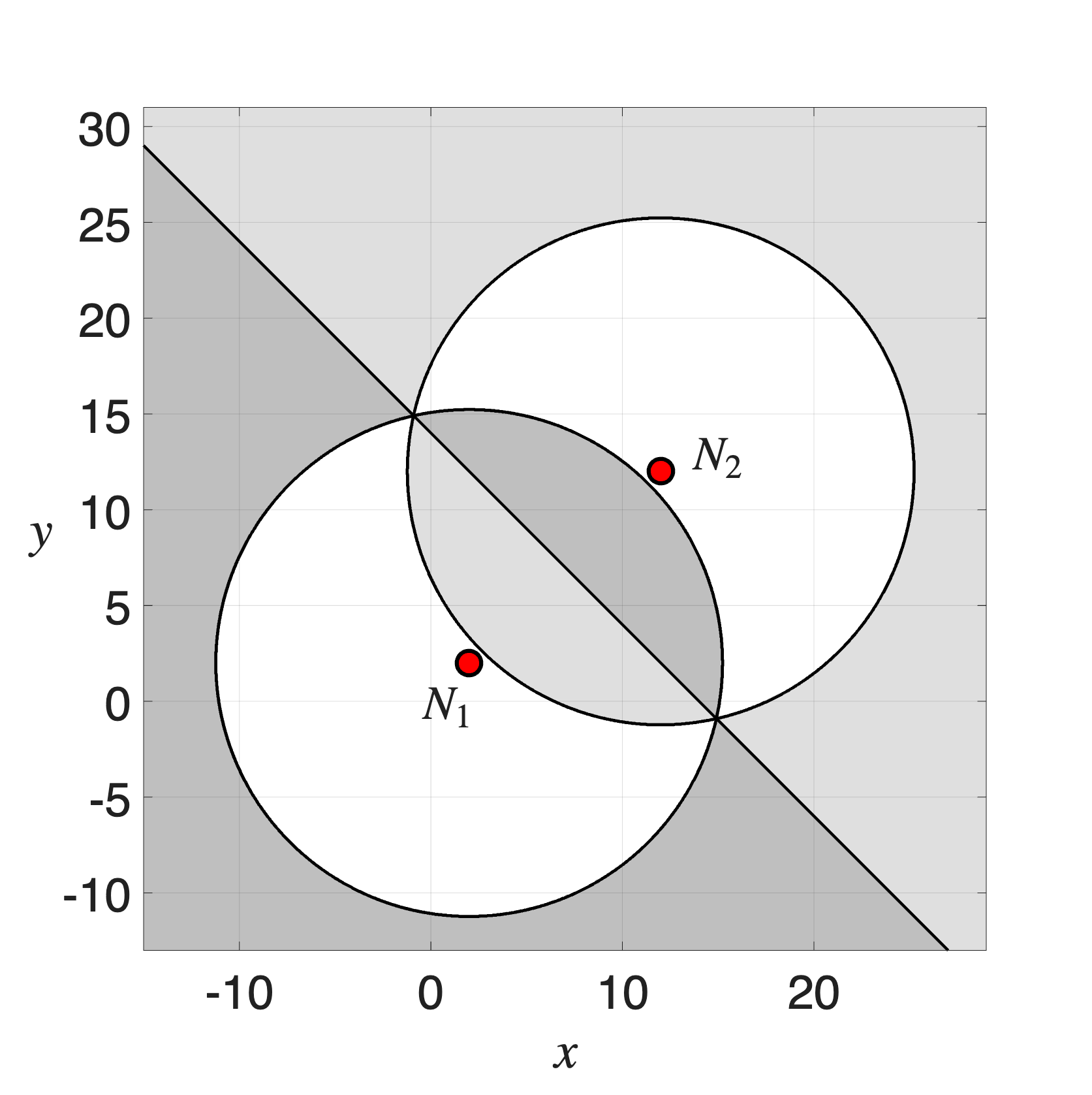}
\caption{\small\sf Two fixed nodes and planar regions defined by the second largest distance: $\varphi(x,y,t) = s_{12}^2$ (white), $s_{02}^2$ (light grey) or $s_{01}^2$ (dark grey).}
\label{xy_fixed_nodes_free_tf}
\label{fig:regions}
\end{figure}

When the positions of the ground nodes $N_1$ and $N_2$ are fixed and known, the function $\varphi$ becomes a function of $(x,y)$ alone. Indeed, denote the coordinates of the ground nodes as $N_1:=(x_1,y_1,z_1)$ and $N_2:=(x_2,y_2,z_2)$. Recalling that the height of the UAV is constant and is denoted by $\bar z$, we can write
\begin{equation}\label{finew}
  \varphi(x,y,t)= \max\{\min\{g_1(x,y),g_2(x,y)\},\min\{g_1(x,y),p\},\min\{g_2(x,y),p\}   \} =:\widehat{\varphi}(x,y),   
\end{equation}
where $g_1(x,y):=(d((x,y,\bar{z}),N_1))^2$, $g_2(x,y):=(d((x,y,\bar{z}),N_2))^2$, and $p:=(d(N_1,N_2))^2$. This shows that $\varphi$ becomes a function of $(x,y)$ alone, and we denote the resulting function by $\widehat{\varphi}$. 
In this situation, the inequalities in each case in~\eqref{eqn:phi_explicit} that define $\widehat{\varphi}$ induce a partition of the $(x,y)$ plane into three regions, depending on whether the second largest distance is reached at $g_{1},g_{2}$ or the constant value $p$. These regions are indicated in Figure~\ref{fig:regions}, as well as identically shown in Figures~\ref{xy_fixed_nodes_free_tf} and \ref{xy_fixed_nodes_tf=8} for Scenarios 1 and 2, respectively. The regions are depicted in three colours, white, light grey and dark grey.

In these figures, the white region corresponds to points $(x,y)$, where $\widehat{\varphi}(x,y)=p$, the dark grey region is where $\widehat{\varphi}(x,y)=g_1(x,y)$, and the light grey region is where $\widehat{\varphi}(x,y)=g_2(x,y)$. We obtain six regions with disjoint interiors. In the boundaries of these regions, either two or three of the functions coincide. 

We briefly indicate here how the regions and their boundaries in Figure~\ref{fig:regions} are calculated in Scenarios 1 and 2. In these scenarios, we have $N_1=(2,2,0)$ and $N_2=(12,12,0)$, and the height of the UAV is $\bar{z}=5$.  Writing $g_1(x,y)=g_2(x,y)$ and simplifying the resulting expression gives the line $x+y=14$, which passes through the two points at the intersection of the circles. To obtain the circles, first write $g_1(x,y)=p=(d((2,2,0),(12,12,0)))^2=200$ to obtain the circle $(x-2)^2+(y-2)^2=175$. This gives one of the circles. Similarly, the remaining circle, which has the same radius, is obtained by writing $g_2(x,y)=p$. It is easy to check that the two points where the circles intersect are $P_1:=(7-(5/2)\sqrt{10},7+(5/2)\sqrt{10} )$ and $P_2:=(7+(5/2)\sqrt{10},7-(5/2)\sqrt{10} )$.  As we mentioned in Remark \ref{rem:Clarke}, at these two points the Clarke subdifferential is the convex hull of the gradients of the three functions at each of the points $P_1$ and $P_2$; that is,
\[
\partial_C \varphi(P_1)={\rm co }\{0, \nabla g_1(P_1),\nabla g_2(P_1)\},\mbox{ and } \partial_C \varphi(P_2)={\rm co }\{0, \nabla g_1(P_2),\nabla g_2(P_2)\}. 
\]
where ${\rm co }\{D\}$ denotes the convex hull of the set $D$. At a point $P\not\in \{P_1,P_2\}$ where exactly two of the functions coincide, the Clarke subdifferential is equal to the convex hull of the gradients of those two functions. For example, at a point $P=(x,y)\not\in \{P_1,P_2\}$ that belongs to the line, we have $g_1(x,y)=g_2(x,y)\neq p$, and hence the Clarke subdifferential is given by
\[
\partial_C \varphi(P)={\rm co }\{ \nabla g_1(P),\nabla g_2(P)\}\,. 
\]

Note that the trajectory in Figure~\ref{xy_fixed_nodes_free_tf} reflects the behaviour of the function $S(t)$ in Figure~\ref{S_fixed_nodes_free_tf}. Indeed, $S(t)$ is initially $s_{02}$ (corresponding to the light grey region), then becomes $s_{12}$ (in the white region) and finally becomes $s_{01}$ (in the dark grey region).

The same can be observed for Figures \ref{xy_fixed_nodes_free_tf} and \ref{xy_fixed_nodes_tf=8} for Scenario 2, where the trajectory changes regions 5 times. This analysis cannot be performed for Scenario 3, in which the positions of the ground nodes evolve with time $t$.  

Finally, we would like to point out that the intersection of the two discs in Figure~\ref{fig:regions} is also called the {\em vesica piscis lens}\footnote{Even though the study and application of the intersection of two disks goes back to Babylonian Clay Tablets (c. 1800--1600 BCE), the Latin phrase {\em vesica piscis} was introduced by Kerrich in an 1820 paper to describe the pointed lens proportions used in medieval architecture.
}, and in our setting it is the set of all UAV positions at which the second-largest distance stays smaller than the the radius of the circle.

\subsection{Scenarios and computations}
\label{sec:scenarios}

Problem~(NCL)$_h$ is solved by the AMPL--Ipopt suite under three scenarios, which are elaborated in more detail below.  The number of subdivisions (or the time grid size) $N$ is chosen to be $5000$ for Scenarios 1 and 3, and $10000$ for Scenario~2.  The tolerances for Ipopt are taken as {\tt tol=1e-8} and {\tt acceptable\_tol=1e-8}. We point out that with smaller $N$, for example $N = 1000$ or $2000$, it was not possible to achieve a desired accuracy with Ipopt, presumably due to the nonsmoothness of the problem in $(x,y)$.  We re-iterate that Ipopt is a differentiable optimization solver, and it is to our pleasant surprise that it still produces reasonably good approximations to a solution for the instances of the problem that we study in this paper.

The Lagrange multipliers of the discretized ODE constraints in Problem~(NCL)$_h$ in an AMPL code constitute the discretized adjoint variables for the optimal control problem~(NCL) and are provided by AMPL.  These variables are in turn used to construct the switching functions, and thus they facilitate a numerical verification of the necessary optimality conditions, namely the maximum principle.

For all three scenarios, the solutions are graphically shown in Figures~\ref{fig:scenario_1}--\ref{fig:scenario_3}. The UAV starts its movement at $(x(0),y(0)) = (4,30)$ and ends at $(x(t_f),y(t_f)) = (7,7)$ with $\theta(t_f) = -45$ degrees, and the control variables (linear and angular velocities) are constrained as $6\le v(t)\le 10$ and $-2\le u(t)\le 2$, all with appropriate units.  In Scenario~3, $\theta(0) = 80$ degrees.  See also the movies animating the motions in each scenario attached to this paper.

In Scenarios~1 and 2, the ground nodes are fixed. Namely, in the $(x,y)$ plane they are located at $(2,2)$ and $(12,12)$, respectively.  They are depicted by (red) circles.  We note that the terminal position $(7,7)$ of the UAV in the $(x,y)$ plane is represented by a (blue) triangle and is the closest position to the fixed ground nodes.  In Scenario~3, both ground nodes are in a circular motion in the $(x,y)$ plane.  We stress that the triangle that depicts the UAV in the diagrams and graphs does not necessarily indicate the orientation of the UAV.

\subsubsection{Scenario 1}
\label{sec:senario1}

\begin{figure}[t!]
\centering
\begin{subfigure}{.45\textwidth}
\centering
\includegraphics[width=\textwidth]{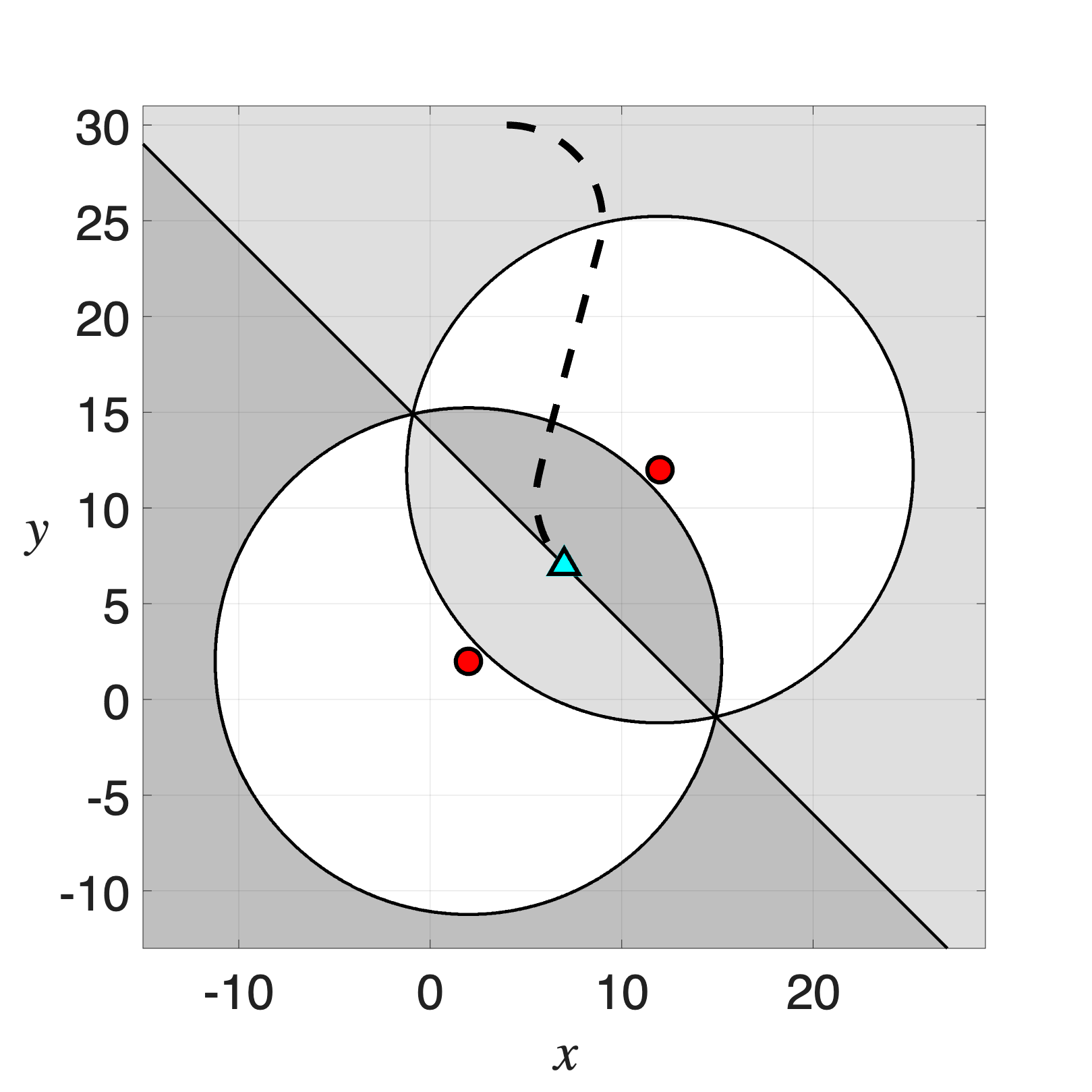}
\caption{UAV motion with two fixed ground nodes}
\label{xy_fixed_nodes_free_tf}
\end{subfigure}
\\[4mm]
\begin{subfigure}{.32\textwidth}
\centering
\includegraphics[width=\textwidth]{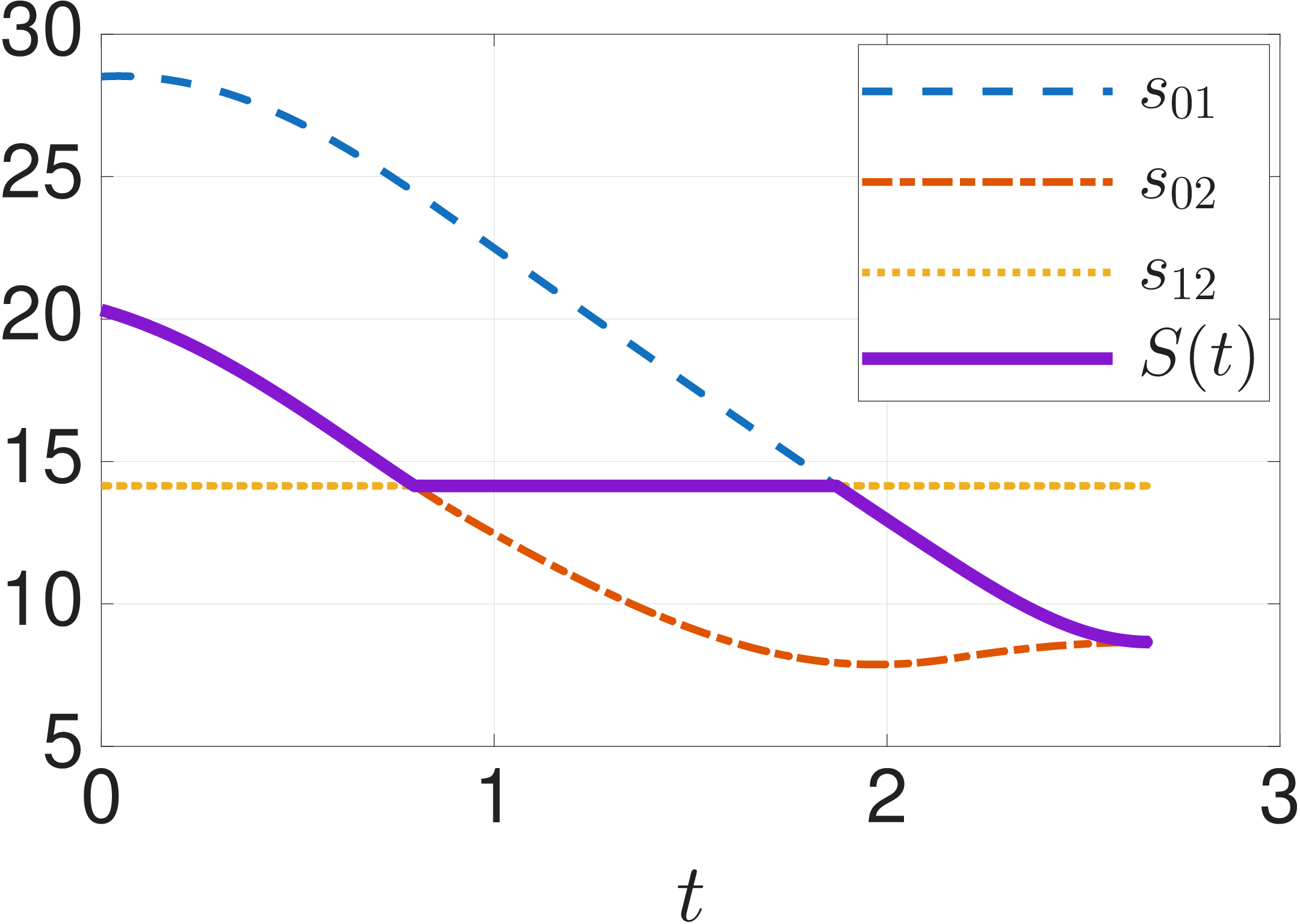}
\caption{Second largest distance $S$}
\label{S_fixed_nodes_free_tf}
\end{subfigure}
\begin{subfigure}{.32\textwidth}
\centering
\includegraphics[width=\textwidth]{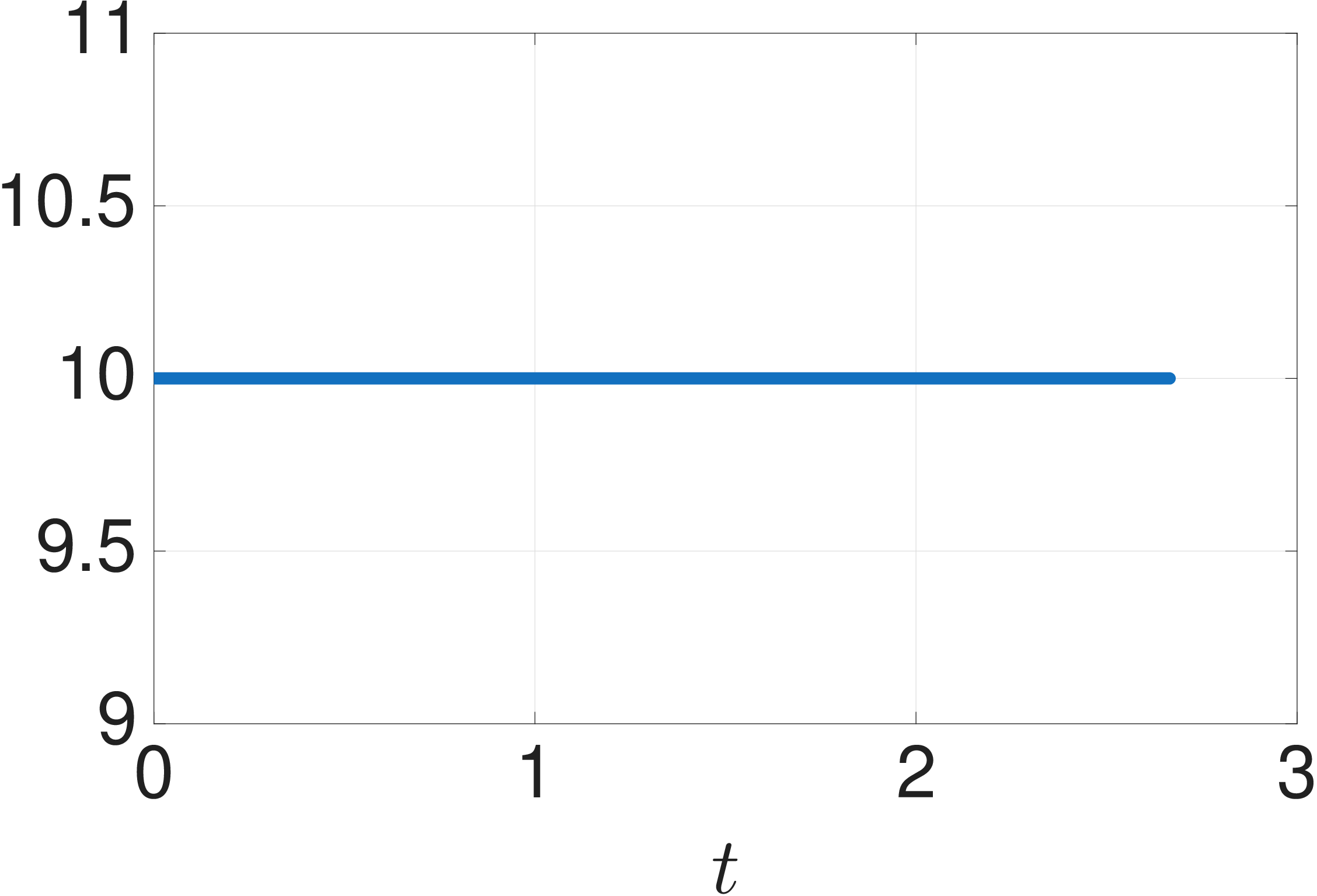}
\caption{Linear velocity $v$}
\label{v_fixed_nodes_free_tf}
\end{subfigure}
\begin{subfigure}{.32\textwidth}
\centering
\includegraphics[width=\textwidth]{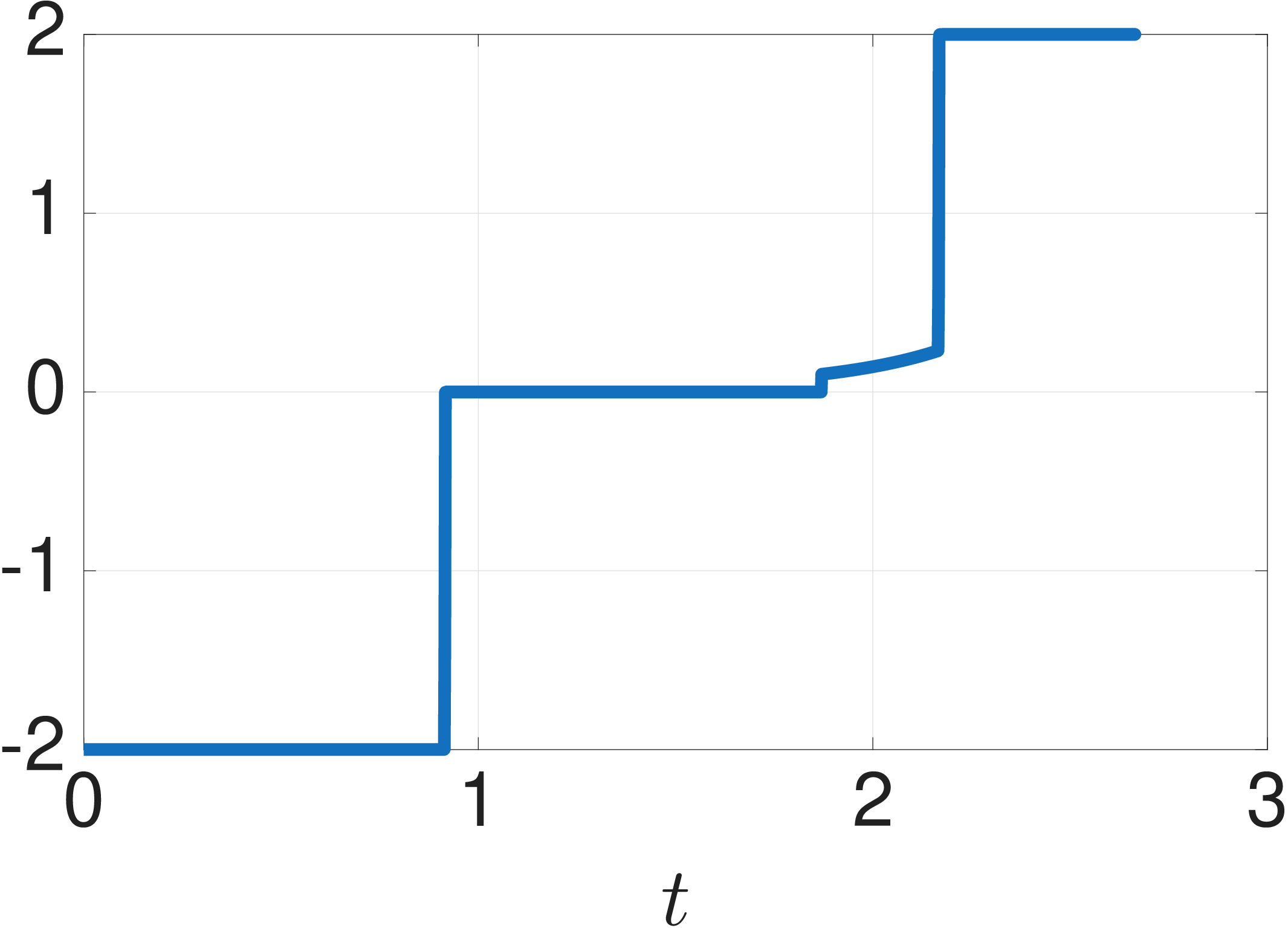}
\caption{Angular velocity $u$ (or $\dot{\theta}$)}
\label{u_fixed_nodes_free_tf}
\end{subfigure}
\\[4mm]
\begin{subfigure}{.32\textwidth}
\centering
\includegraphics[width=\textwidth]{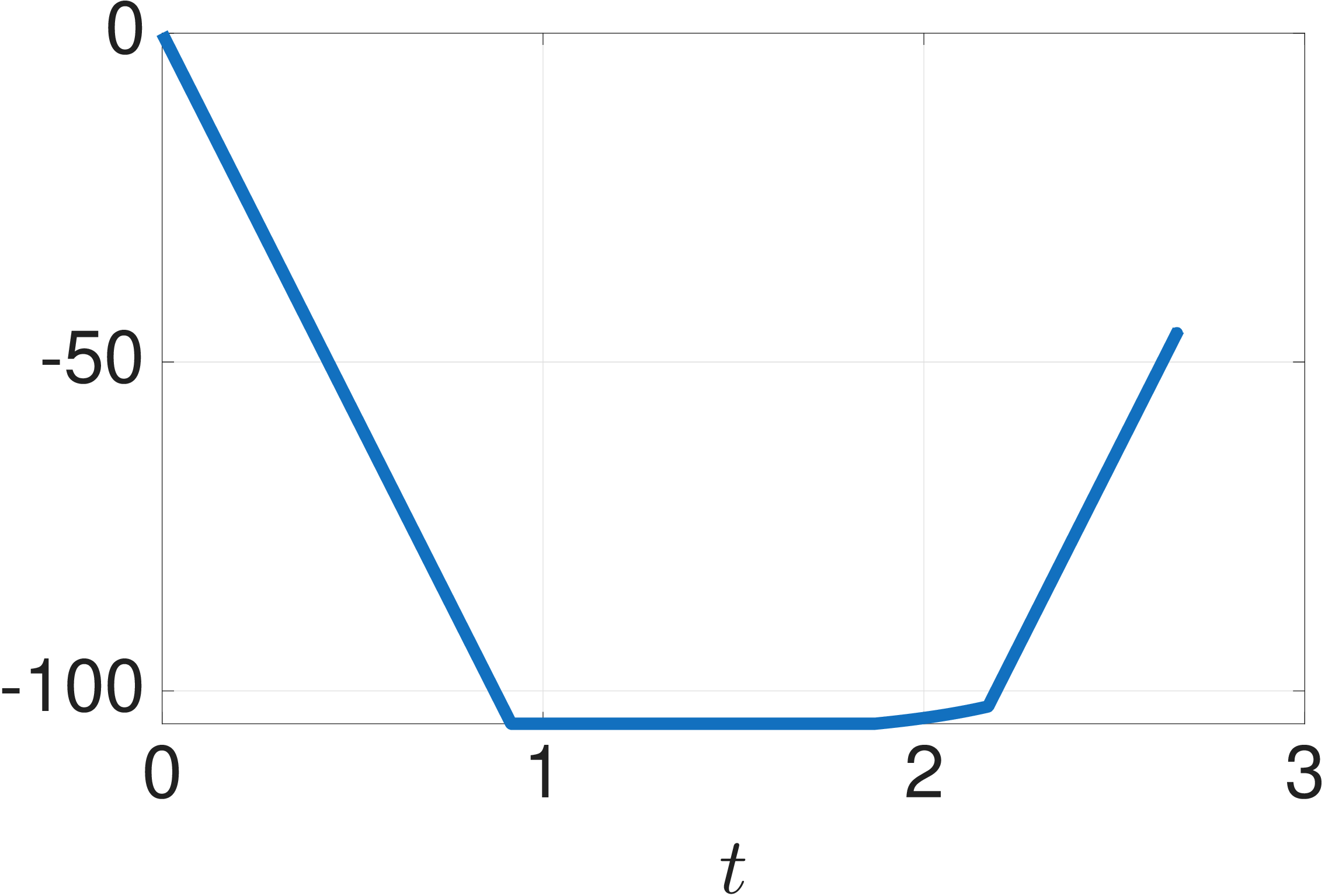}
\caption{Angle $\theta$}
\label{theta_fixed_nodes_free_tf}
\end{subfigure}
\begin{subfigure}{.32\textwidth}
\centering
\includegraphics[width=\textwidth]{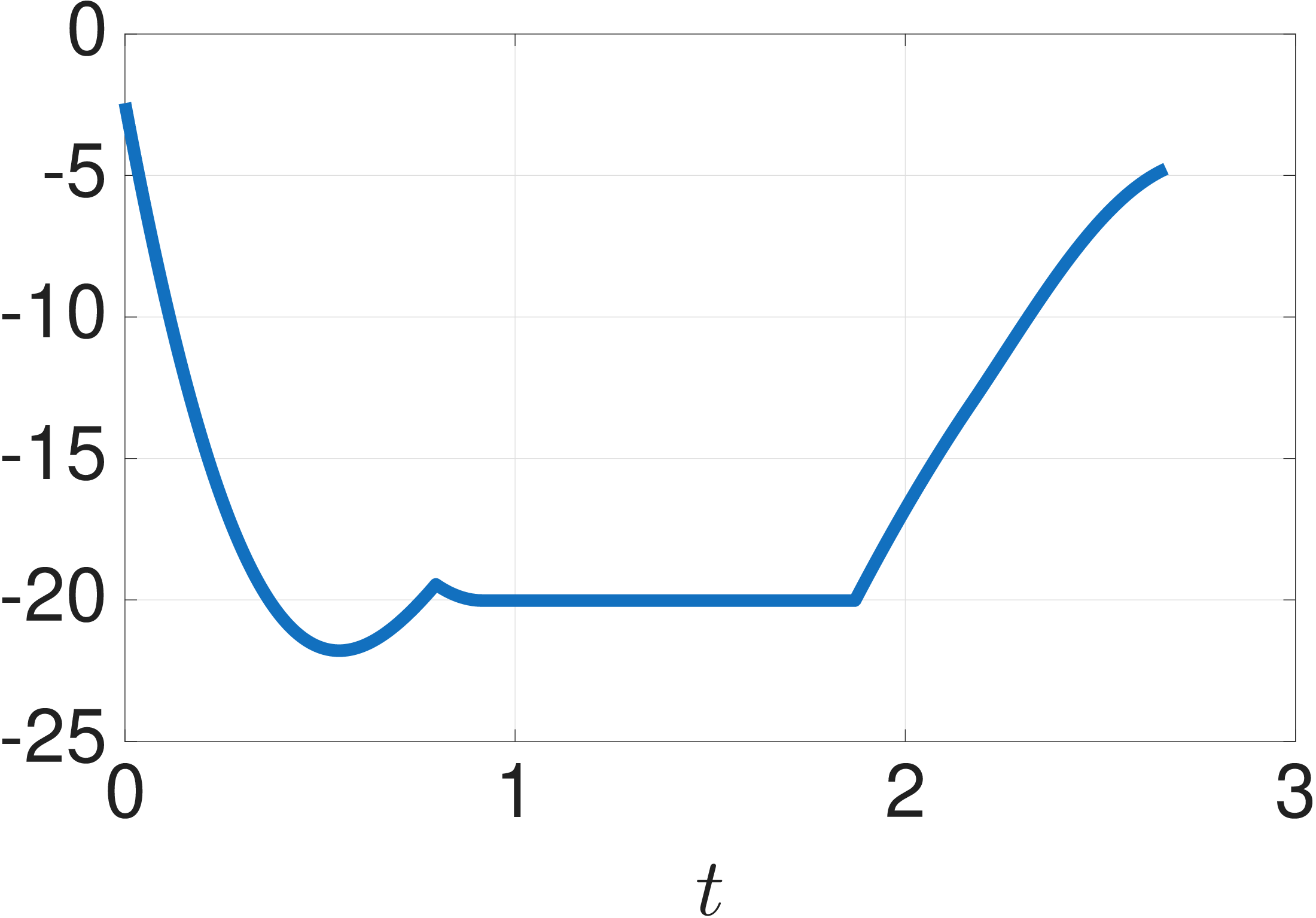}
\caption{Switching function $\sigma_v$}
\label{sigma_v_fixed_nodes_free_tf_Sc1}
\end{subfigure}
\begin{subfigure}{.32\textwidth}
\centering
\includegraphics[width=\textwidth]{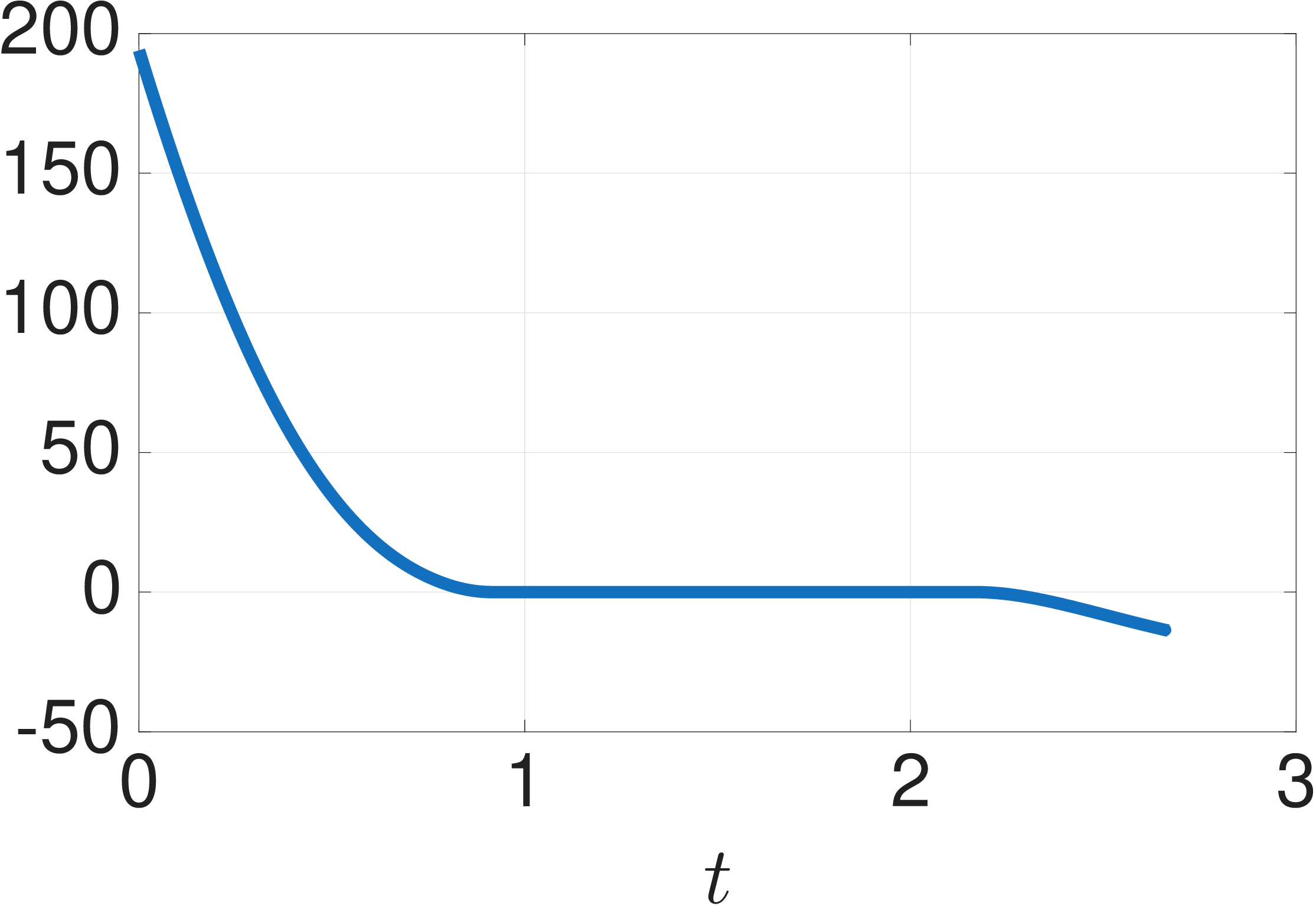}
\caption{Switching function $\sigma_u$}
\label{sigma_u_fixed_nodes_free_tf_Sc1}
\end{subfigure}
\caption{\small\sf Scenario~1: The UAV maximizes connectivity along its trajectory while it travels from $(x(0),y(0)) = (4,30)$ to $(x(t_f),y(t_f)) = (7,7)$ with $\theta(0) = 0$, $\theta(t_f) = -45$ degrees and free $t_f$.}
\label{fig:scenario_1}
\end{figure}

In this scenario, the terminal time $t_f$ is free; in other words, $t_f$ is another optimization variable which is to be determined just like the state and control variables.  The numerical solution of Problem~(NCL) is depicted graphically in Figure~\ref{fig:scenario_1}.  The AMPL--Ipopt suite has found the terminal time $t_f = 2.668$, correct to 3 decimal places (dp).

Figure~\ref{xy_fixed_nodes_free_tf} shows the computed optimal trajectory of the UAV, which starts in a region (light grey) where $s_{02}$ is the second largest distance and travels through two other regions (first white and then dark grey) where first $s_{12}$ and then $s_{01}$ is the second largest distance.  In other words, the second largest distance function $S(t)$ takes on the sequence of values $\{s_{02}, s_{12}, s_{01}\}$, as can be observed in the graph of $S$ in Figure~\ref{S_fixed_nodes_free_tf}.

The control $v$ turns out to be constant, i.e. $v(t) \equiv v_{\max} = 10$, with $\sigma_v(t) < 0$ for all $t\in[0,t_f]$, verifying \eqref{eq:opt_v}, as can be observed in Figures~\ref{v_fixed_nodes_free_tf} and \ref{sigma_v_fixed_nodes_free_tf_Sc1}.  In other words, $v$ is of bang--bang type with no switching.  On the other hand, the control $u$ is of the bang--singular--bang type, which is also verified by the sign of $\sigma_u(t)$ and \eqref{eq:opt_u}, as can be checked in Figures~\ref{u_fixed_nodes_free_tf} and \ref{sigma_u_fixed_nodes_free_tf_Sc1}.  In particular, $u$ is singular when $\sigma_u(t) = 0$ over a subinterval, as can be seen in Figure~\ref{sigma_u_fixed_nodes_free_tf_Sc1}.

It is interesting to note that in the interval where $\sigma_u(t) = 0$, the singular control $u(t)$ is initially zero, but then jumps and exhibits nonzero behaviour.  This is consistent with the maximum principle, and we can explain this as follows.  Figure~\ref{S_fixed_nodes_free_tf} tells us that $S$ takes on the sequence of values $\{s_{12}, s_{01}\}$ over the singular subinterval. Furthermore, according to~\eqref{eq:u_sing} in Proposition~\ref{prop:u_sing}, $u = 0$ if $S = s_{12}$ and 

\[
u = 2\,\frac{((y - y_1)\cos\theta - (x - x_1)\sin\theta)}{ \sigma_v }\neq 0,
\]
if $S = s_{01}$ (where we do not show the dependence of variables on $t$ for a clear appearance).  Therefore, in the singular interval, as the UAV moves from a white region to a dark grey region in Figure~\ref{xy_fixed_nodes_free_tf}, we observe a jump in the control function $u$.

By comparing Figures~\ref{u_fixed_nodes_free_tf} and \ref{sigma_u_fixed_nodes_free_tf_Sc1} again, it is clearly seen that $u(t) = u_{\min}= -2$ when $\sigma_u(t) > 0$ and $u(t) = u_{\max} = 2$ when $\sigma_u(t) < 0$.  The corresponding bang (trajectory) arcs are circular: the UAV initially and finally follows circles of radii $|v_{max}/u_{\min}| = 5$ (clockwise) and $|v_{max}/u_{\max}| = 5$ (counter-clockwise), respectively\footnote{We recall that the (instantaneous) turning radius at time $t$ is defined as $r := |v(t)/\dot{\theta}(t)|$.}.  Along the bang arcs, the angle $\theta$ is affine as expected, as can also be seen in Figure~\ref{theta_fixed_nodes_free_tf}.

\subsubsection{Scenario 2}
\label{sec:senario2}

\begin{figure}[t!]
\centering
\begin{subfigure}{.45\textwidth}
\centering
\includegraphics[width=\textwidth]{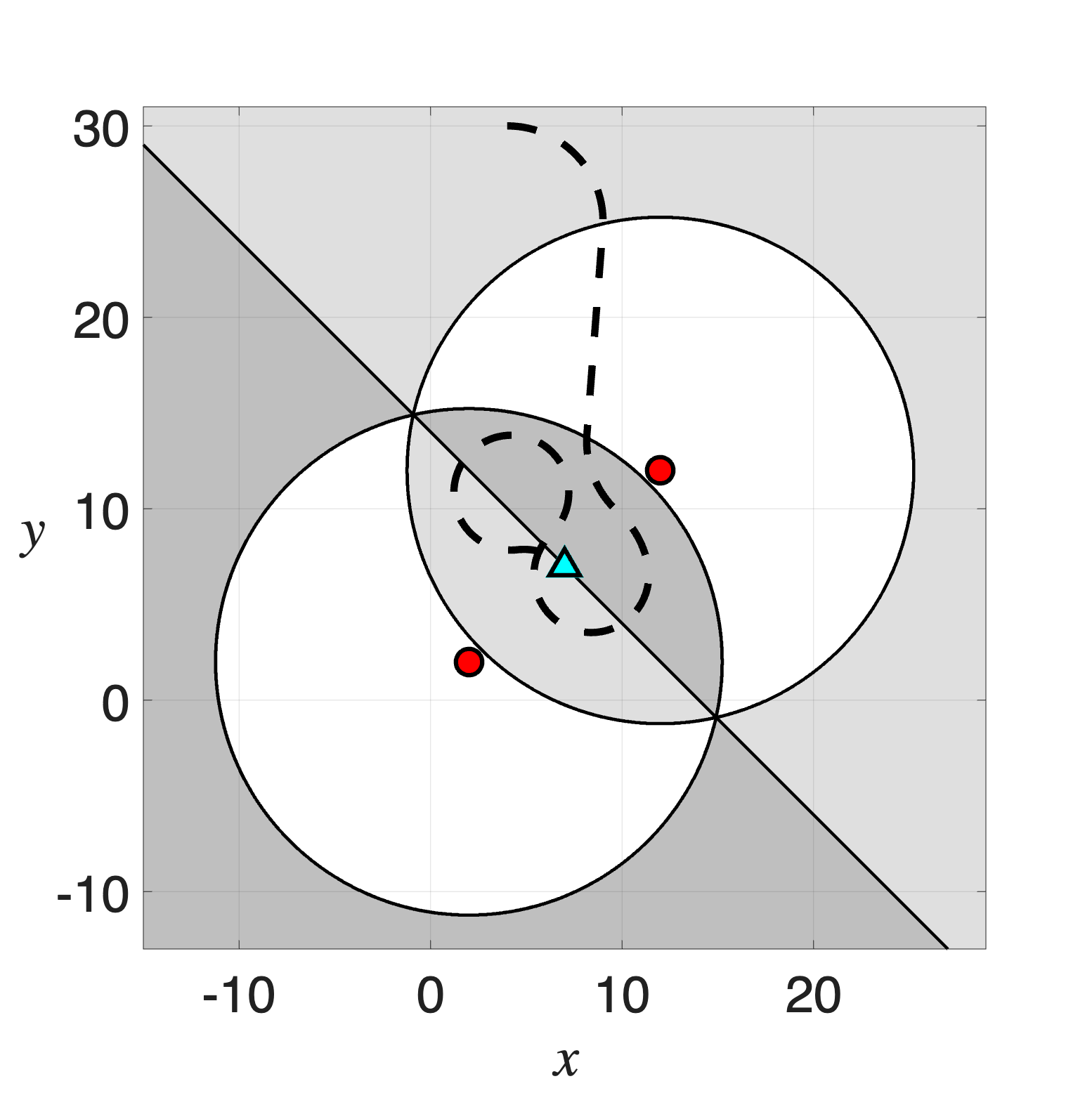}
\caption{UAV motion with two fixed ground nodes}
\label{xy_fixed_nodes_tf=8}
\end{subfigure}
\\[4mm]
\begin{subfigure}{.34\textwidth}
\centering
\includegraphics[width=\textwidth]{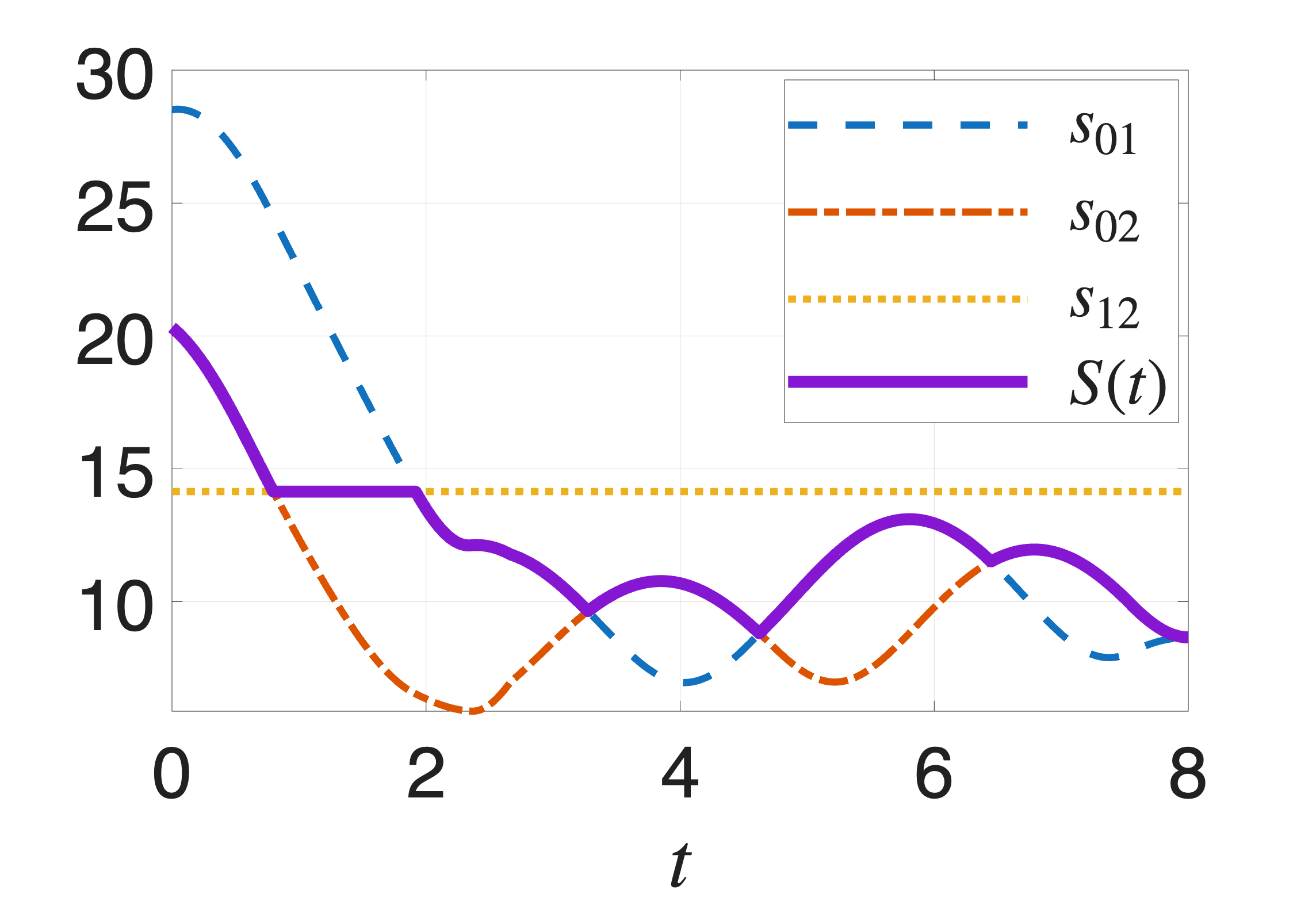}
\caption{Second largest distance $S$}
\label{S_fixed_nodes_tf=8}
\end{subfigure}
\begin{subfigure}{.32\textwidth}
\centering
\includegraphics[width=\textwidth]{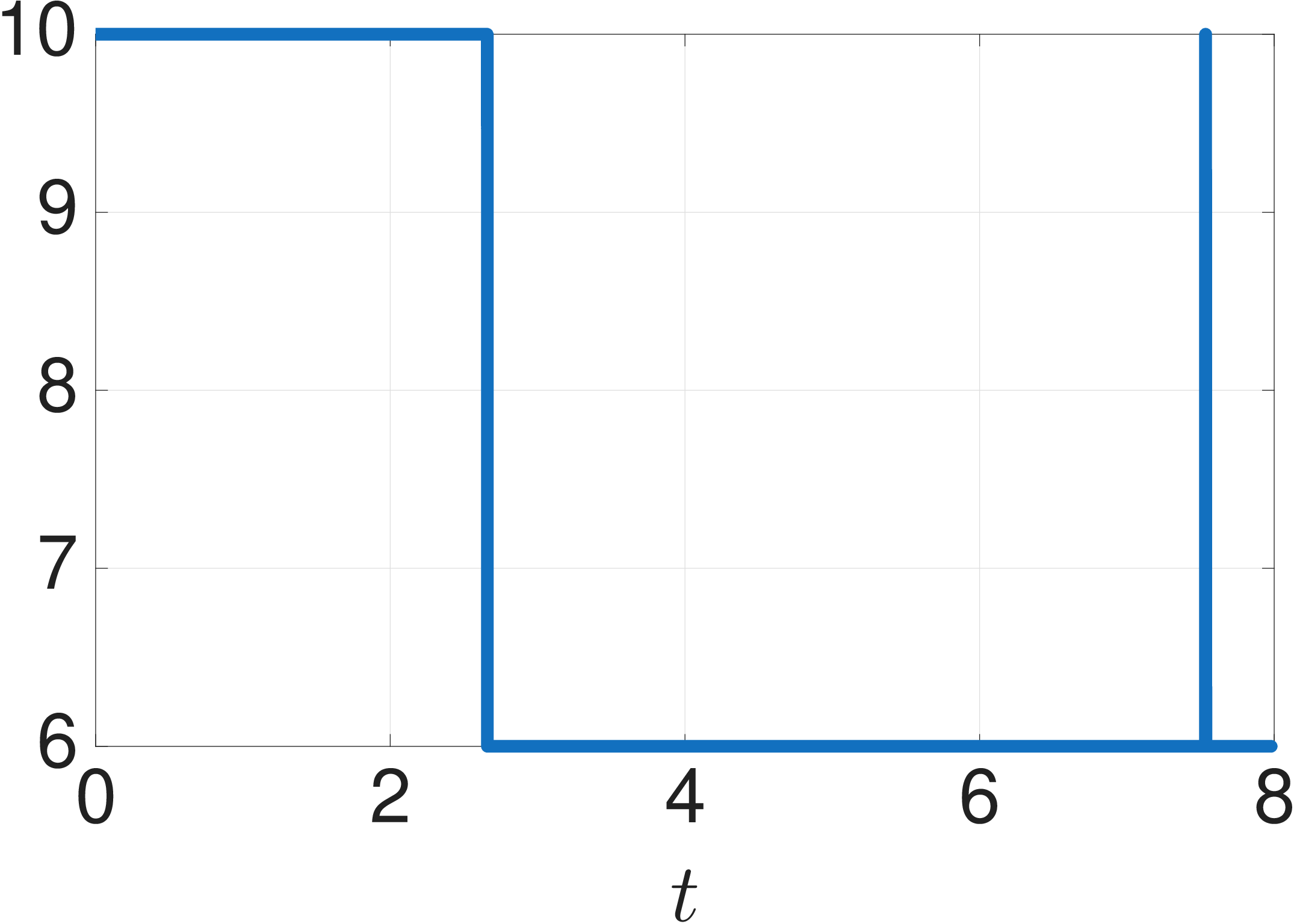}
\caption{Linear velocity $v$}
\label{v_fixed_nodes_tf=8}
\end{subfigure}
\begin{subfigure}{.32\textwidth}
\centering
\includegraphics[width=\textwidth]{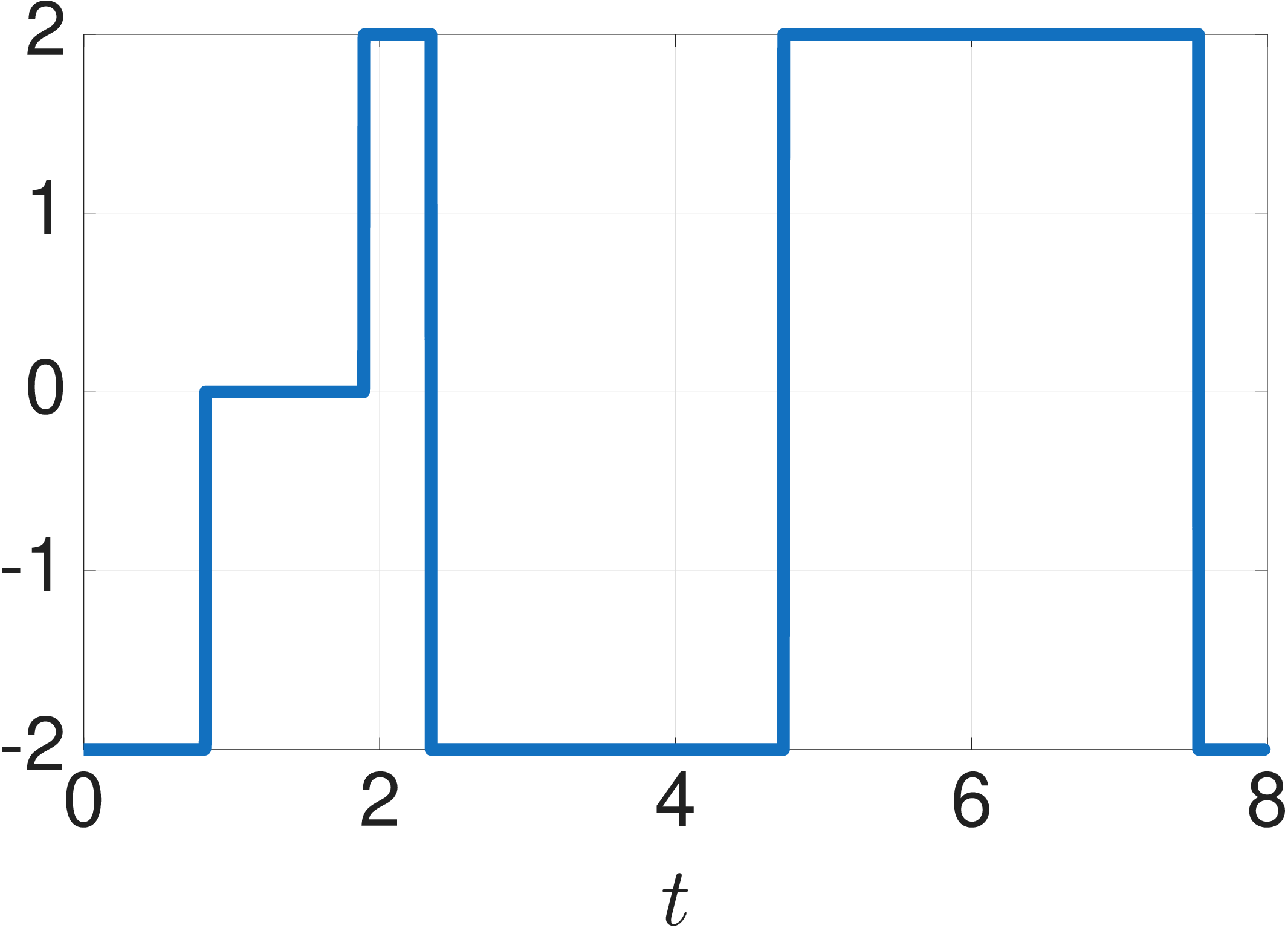}
\caption{Angular velocity $u$ (or $\dot{\theta}$)}
\label{u_fixed_nodes_tf=8}
\end{subfigure}
\\[4mm]
\begin{subfigure}{.32\textwidth}
\centering
\includegraphics[width=\textwidth]{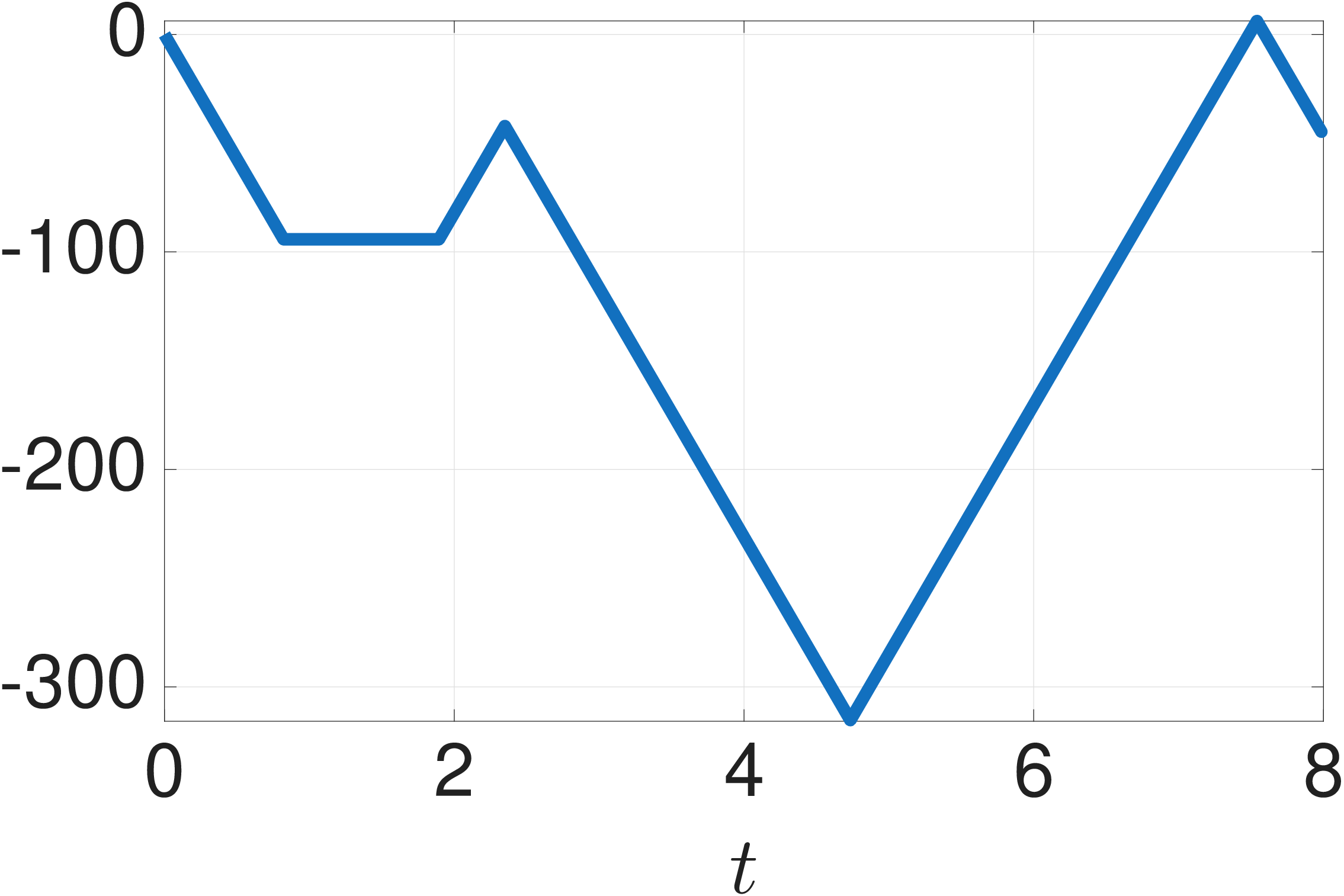}
\caption{Angle $\theta$}
\label{theta_fixed_nodes_tf=8}
\end{subfigure}
\begin{subfigure}{.32\textwidth}
\centering
\includegraphics[width=\textwidth]{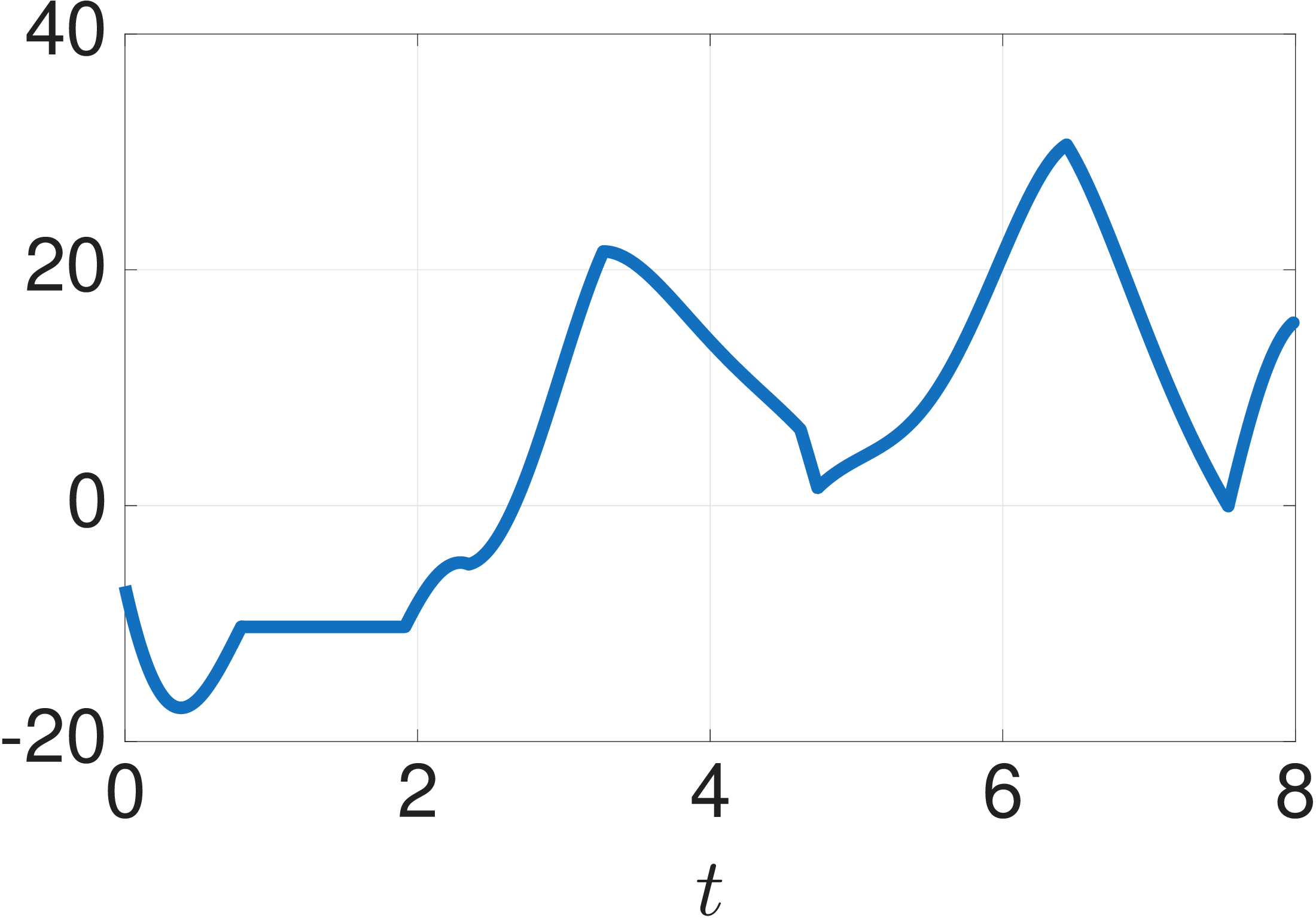}
\caption{Switching function $\sigma_v$}
\label{sigma_v_fixed_nodes_tf=8}
\end{subfigure}
\begin{subfigure}{.32\textwidth}
\centering
\includegraphics[width=\textwidth]{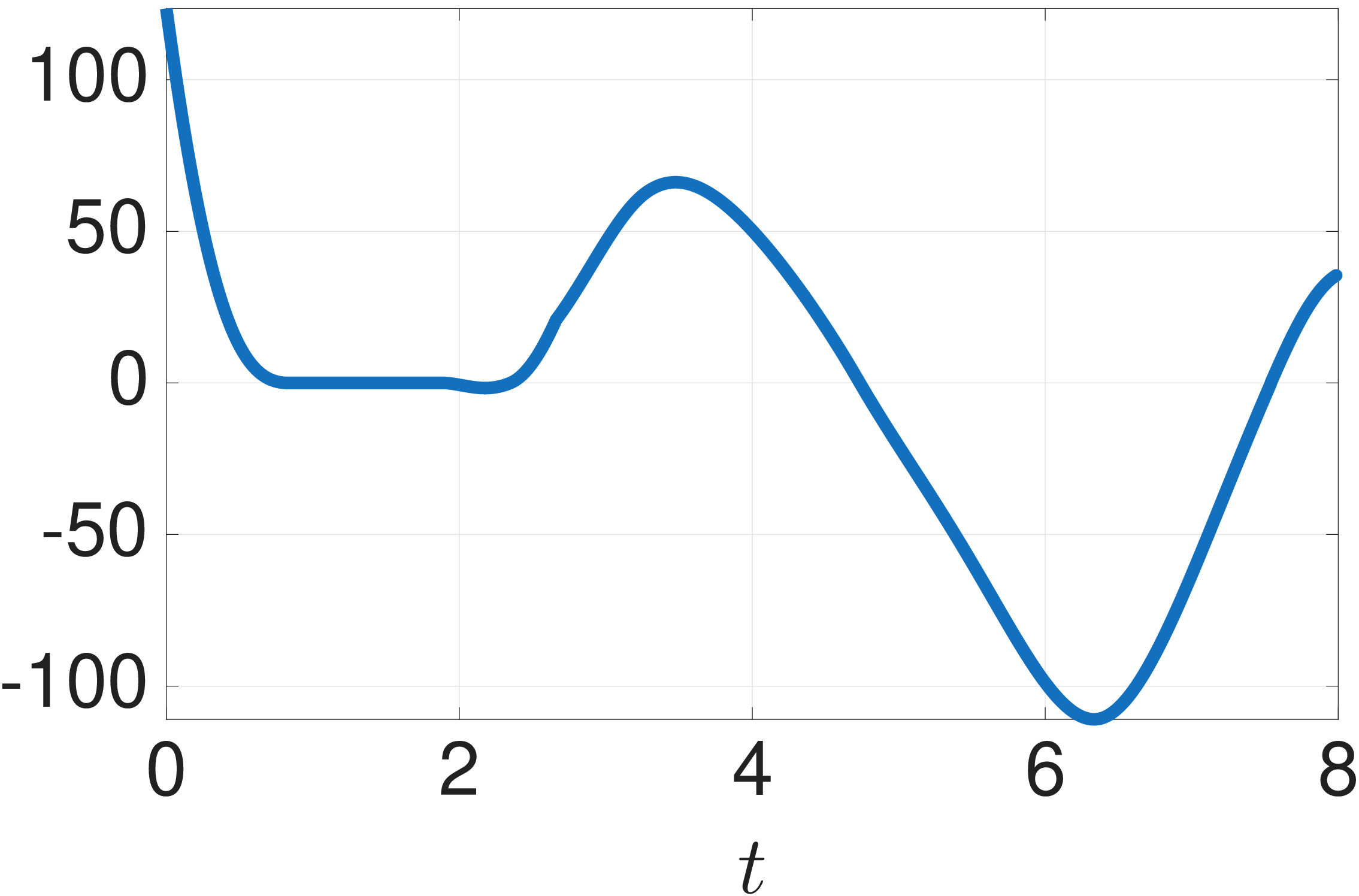}
\caption{Switching function $\sigma_u$}
\label{sigma_u_fixed_nodes_tf=8}
\end{subfigure}
\caption{\small\sf Scenario 2: The UAV maximizes connectivity along its trajectory while it travels from $(x(0),y(0)) = (4,30)$ to $(x(t_f),y(t_f)) = (7,7)$ with $\theta(0) = 0$, $\theta(t_f) = -45$ degrees and $t_f = 8$.}
\label{fig:scenario_2}
\end{figure}

The only difference between Scenario~2 and Scenario~1 is that we set $t_f = 8$.  However, the solution found by the AMPL--Ipopt suite is qualitatively quite different.  Figure~\ref{v_fixed_nodes_tf=8} shows that the control $v$ is bang--bang with three switchings, taking on the sequence of values $\{10,6,10,6\}$, although the third arc is so small that the subinterval is not easily visible.  Figure~\ref{u_fixed_nodes_tf=8} depicts that the control $u$ has five switchings, taking on the sequence of values $\{-2,0,2,-2,2,-2\}$, where the second arc is singular.  These control solutions are verified by Figures~\ref{sigma_v_fixed_nodes_tf=8}--\ref{sigma_u_fixed_nodes_tf=8} where the switching functions cross the $t$-axis at the places of the switchings, except when $u$ is singular, in which case $\sigma_u$ is identically equal to zero.  The corresponding singular control is $u(t) = 0$, which is reconfirmed by~\eqref{eq:u_sing} and the fact that, in the singular subinterval, $S(t) = s_{12}$ by the graph in Figure~\ref{S_fixed_nodes_tf=8}.

The function $S$ takes on the sequence of values $\{s_{02}, s_{12}, s_{01}, s_{02}, s_{01}, s_{02}\}$, which can also be seen in the graph of S in Figure~\ref{S_fixed_nodes_tf=8}.  Figure~\ref{xy_fixed_nodes_tf=8} depicts the UAV trajectory that passes through the six regions associated with these distances.  Using arguments similar to those in Scenario~1, we see that the UAV trajectory in the $xy$-plane is a concatenation of circular arcs of (turning) radii of 5 and 3 units, as well as a single straight line segment which corresponds to the singular control $u = 0$.

\subsubsection{Scenario 3}
\label{sec:senario3}

The main difference between Scenario~3 and Scenario~1 is that it is assumed that the two ground nodes are moving along circular paths in the $(x,y)$ plane, where the circles are of radii 4 and 5 at speeds 0.7 and 0.9 (in appropriate units), respectively, both in the counter-clockwise direction.  The initial orientation angle is taken to be $\theta(0) = 80$, instead of 0, degrees to get a more ``interesting'' (or richer) solution.

\begin{figure}[t!]
\centering
\begin{subfigure}{.40\textwidth}
\centering
\includegraphics[width=\textwidth]{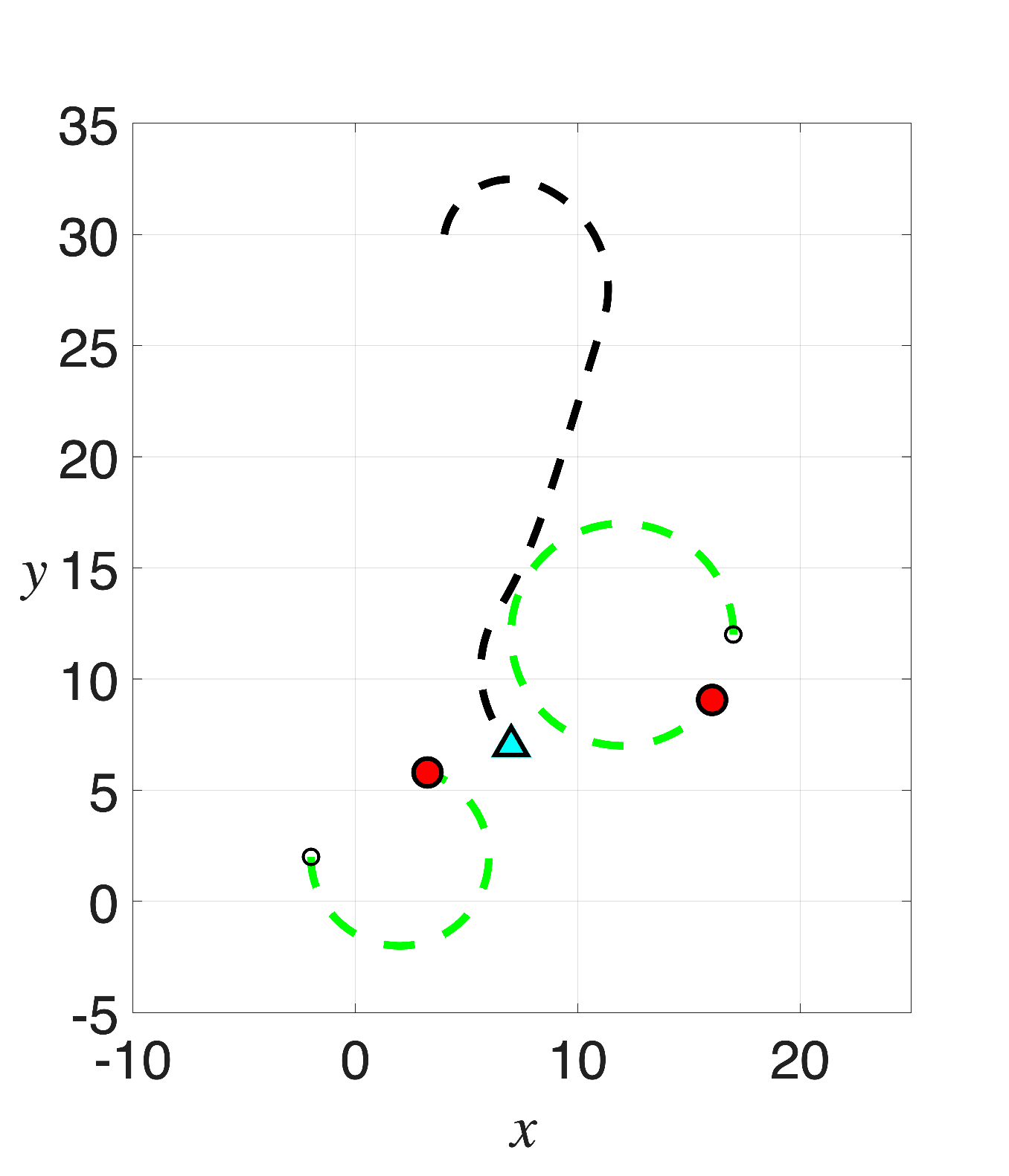}
\caption{UAV motion with moving ground nodes}
\label{xy_circular_nodes_free_tf}
\end{subfigure}
\\[4mm]
\begin{subfigure}{.34\textwidth}
\centering
\includegraphics[width=\textwidth]{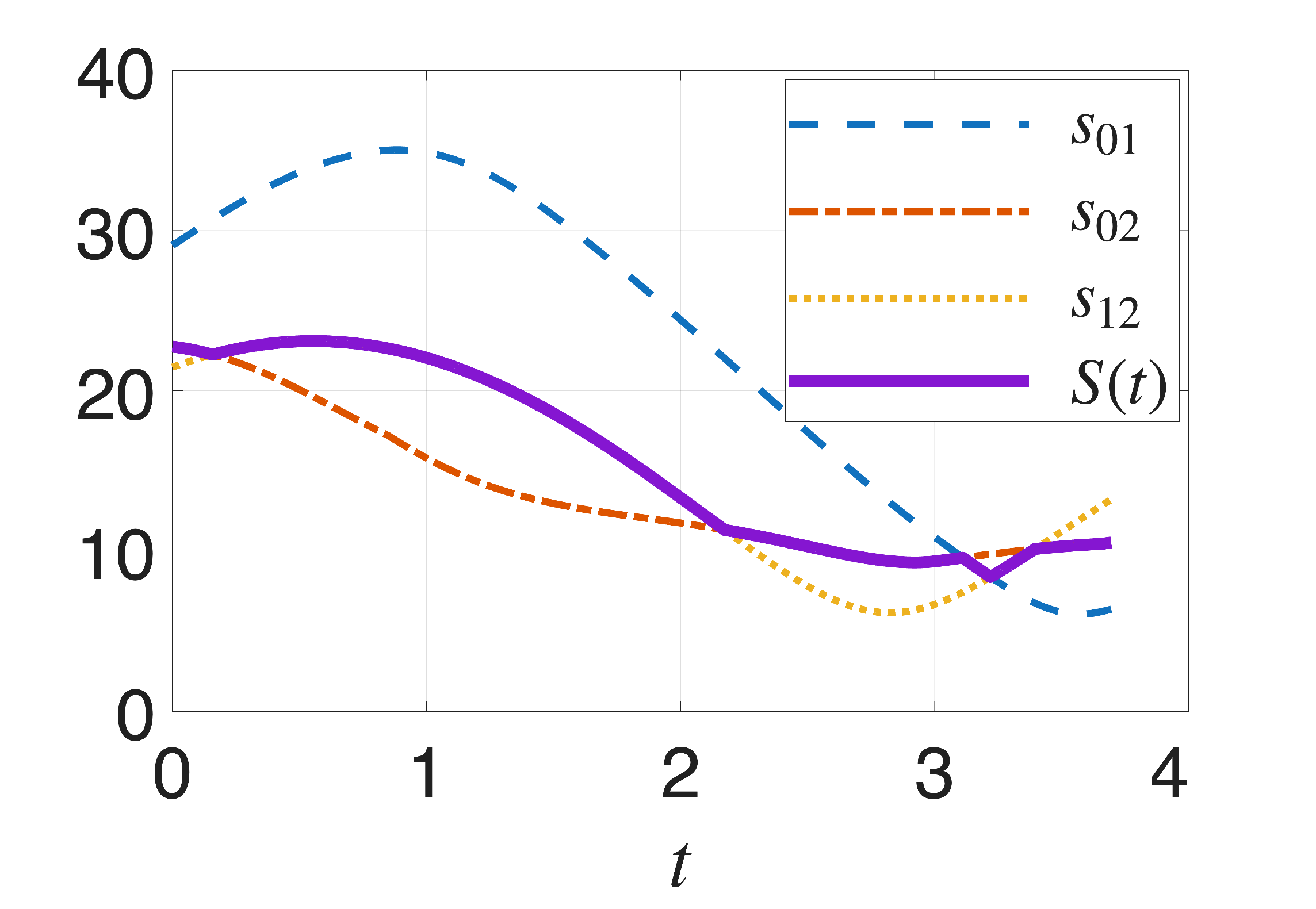}
\caption{Second largest distance $S$}
\label{S_circular_nodes_free_tf}
\end{subfigure}
\begin{subfigure}{.32\textwidth}
\centering
\includegraphics[width=\textwidth]{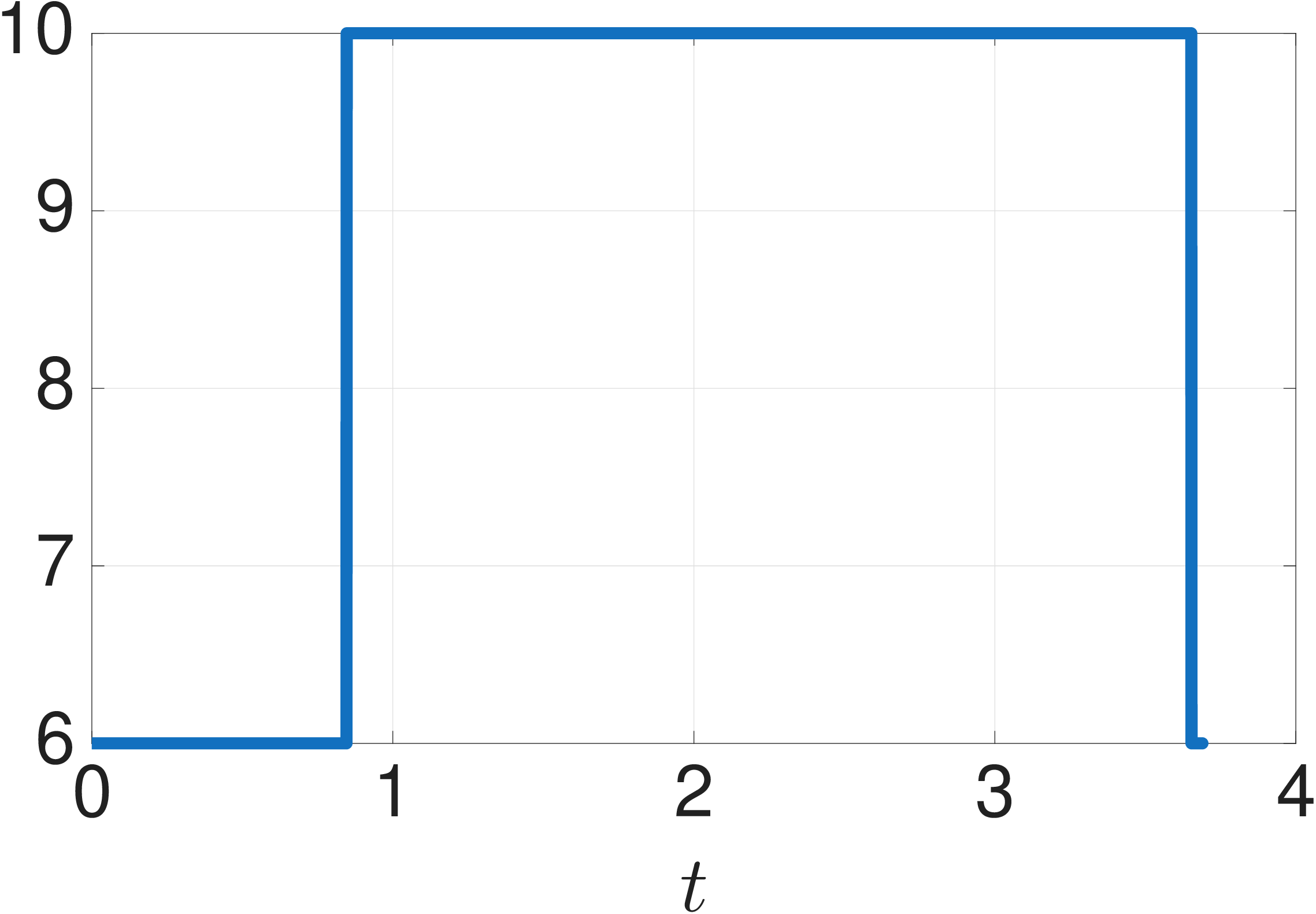}
\caption{Linear velocity $v$}
\label{v_circular_nodes_free_tf}
\end{subfigure}
\begin{subfigure}{.32\textwidth}
\centering
\includegraphics[width=\textwidth]{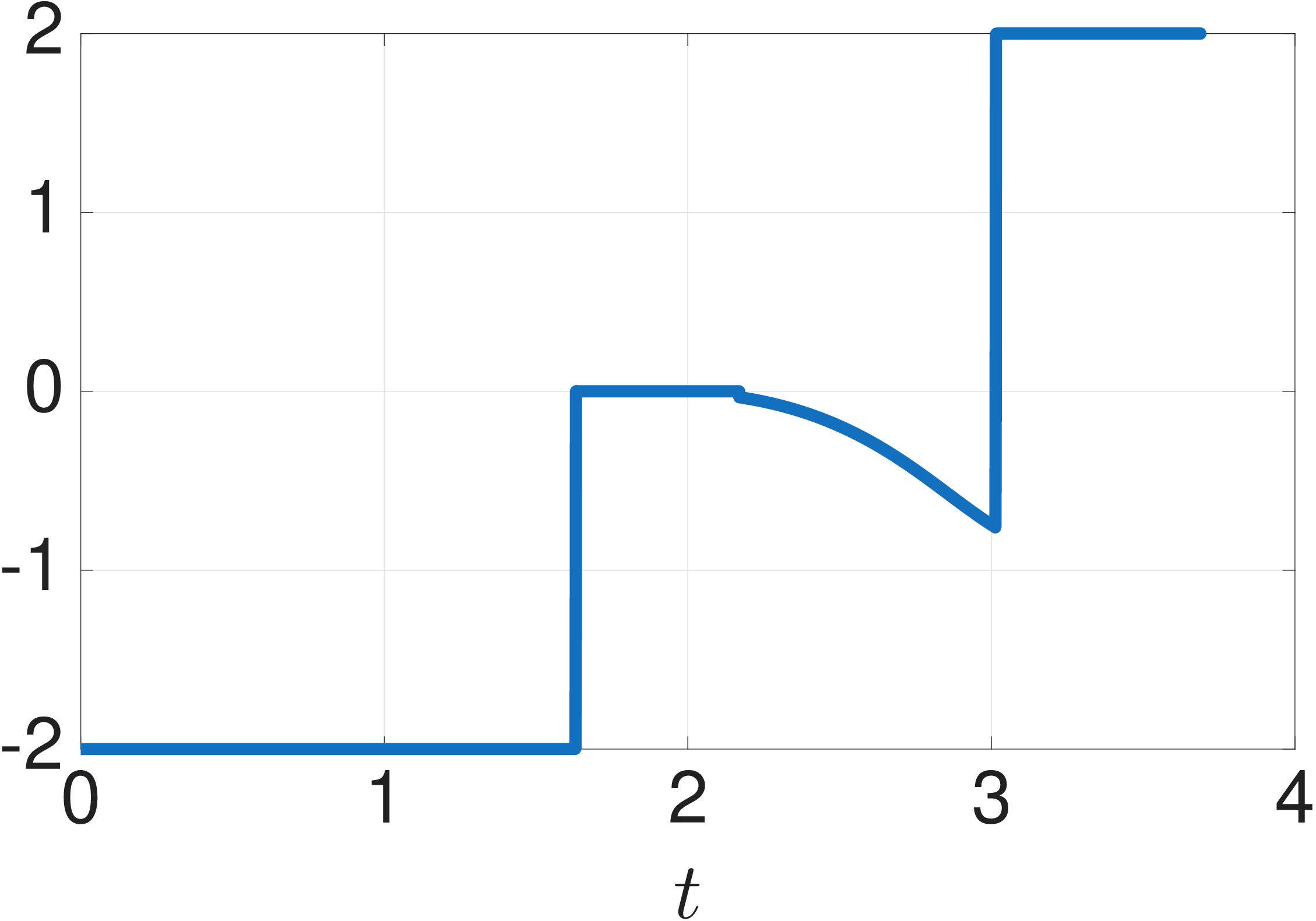}
\caption{Angular velocity $u$ (or $\dot{\theta}$)}
\label{u_circular_nodes_free_tf}
\end{subfigure}
\\[4mm]
\begin{subfigure}{.32\textwidth}
\centering
\includegraphics[width=\textwidth]{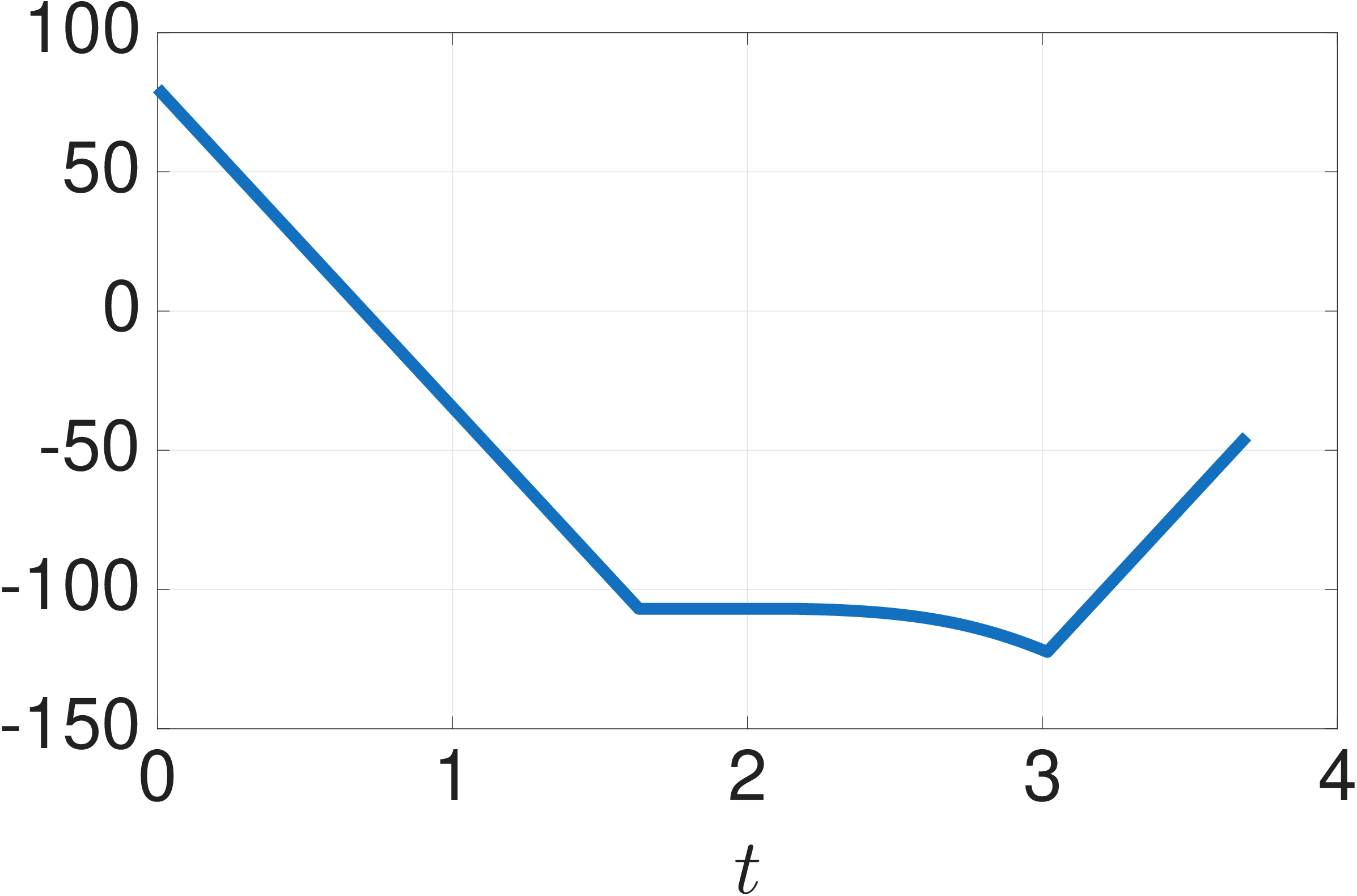}
\caption{Angle $\theta$}
\label{S_circular_nodes_tf=8}
\end{subfigure}
\begin{subfigure}{.32\textwidth}
\centering
\includegraphics[width=\textwidth]{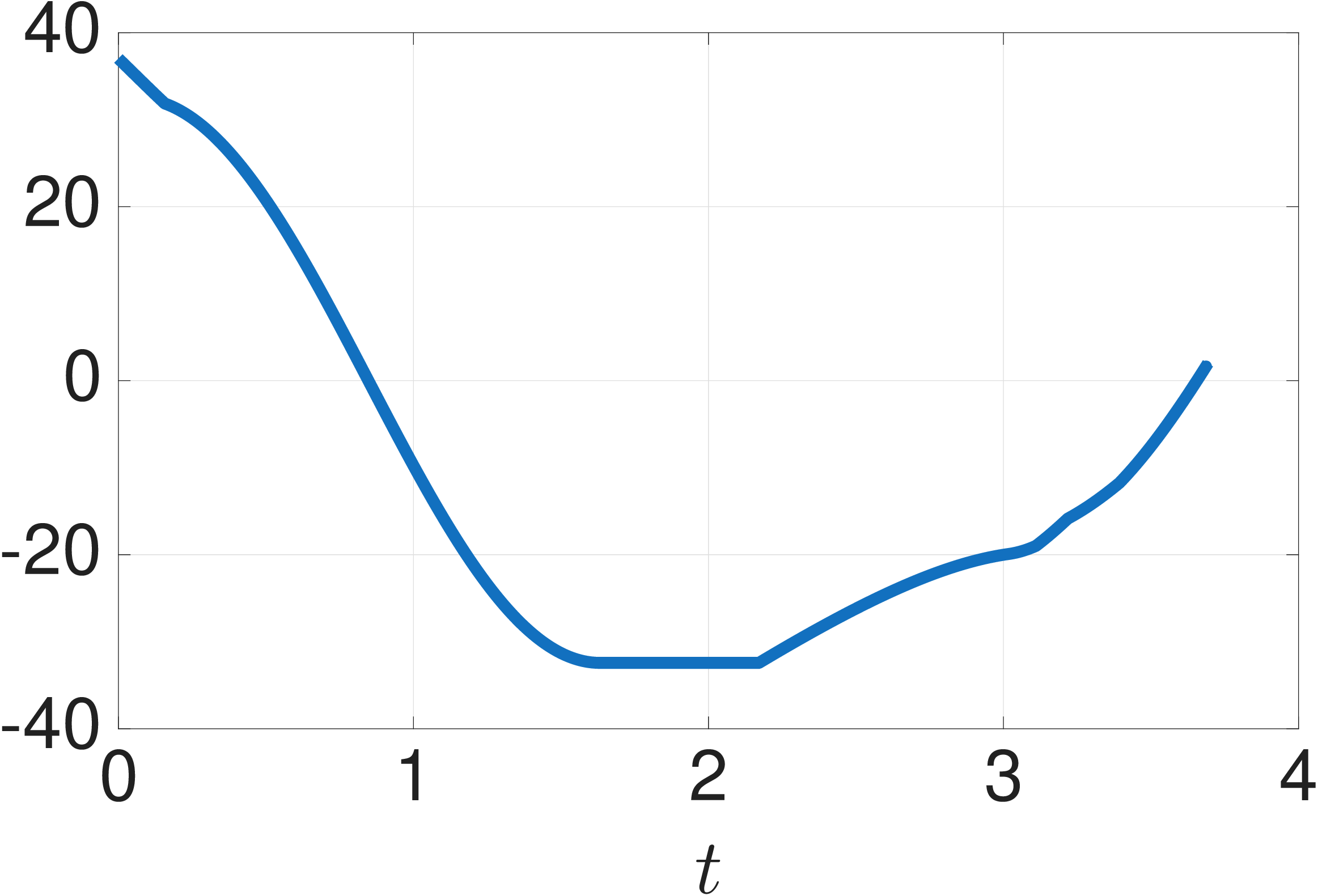}
\caption{Switching function $\sigma_v$}
\label{sigma_v_circular_nodes_free_tf}
\end{subfigure}
\begin{subfigure}{.32\textwidth}
\centering
\includegraphics[width=\textwidth]{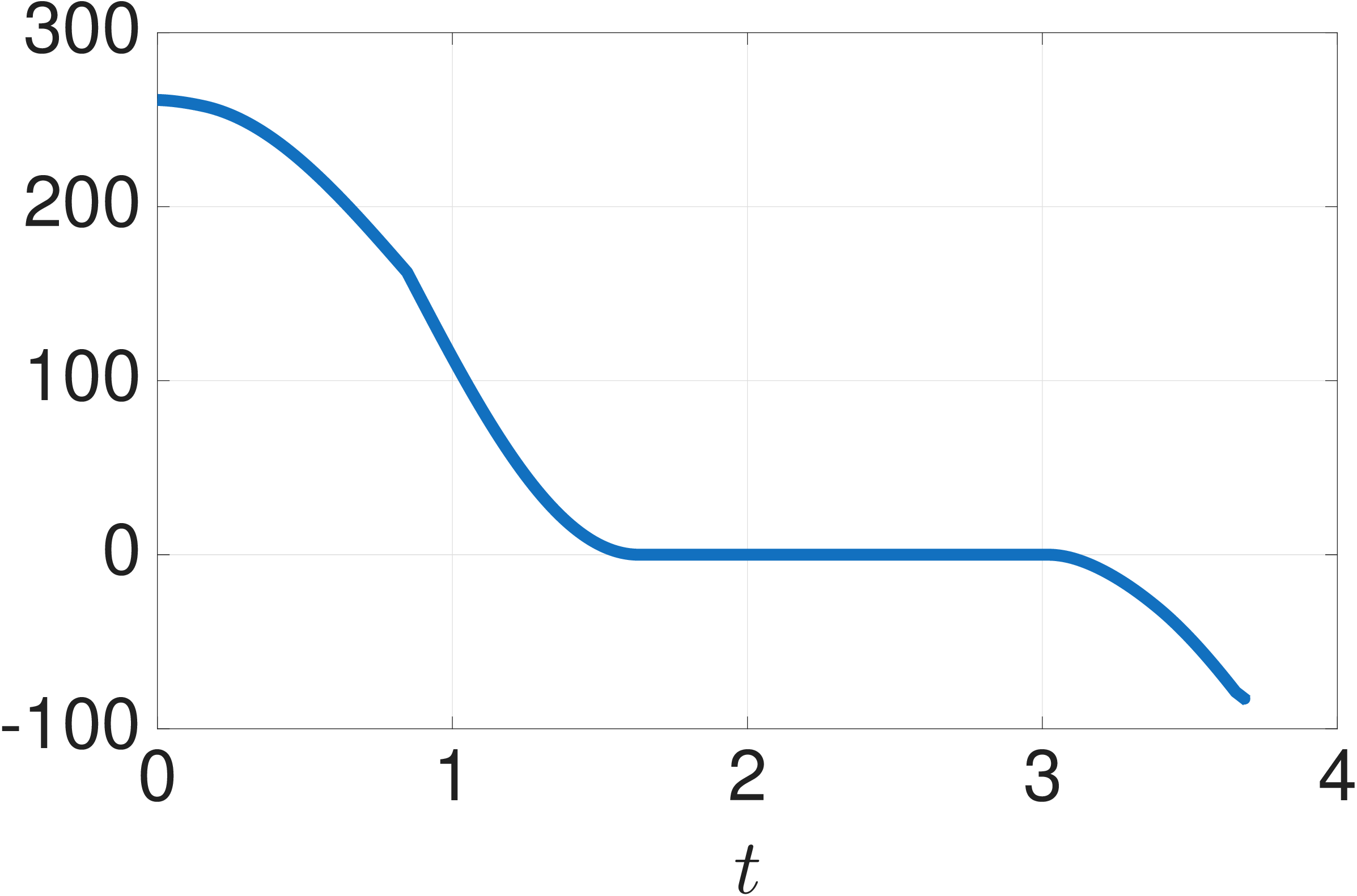}
\caption{Switching function $\sigma_u$}
\label{sigma_u_circular_nodes_free_tf}
\end{subfigure}
\caption{\small\sf Scenario 3: The UAV maximizes connectivity along its trajectory while it travels from $(x(0),y(0)) = (4,30)$ to $(x(t_f),y(t_f)) = (7,7)$ with $\theta(0) = 80$, $\theta(t_f) = -45$ degrees and free $t_f$.  The two ground nodes move counter-clockwise along circular paths of radii 4 and 5 at speeds 0.7 and 0.9 (in appropriate units), respectively.}
\label{fig:scenario_3}
\end{figure}

Since the problem now depends {\em explicitly} on $t$, i.e., the problem is {\em non-autonomous}, the so-called vesica piscis lens (defined in Section~\ref{sec:planar_regions}) and the regions associated with the value of the second distance function $S$ can no longer be shown in Figure~\ref{xy_circular_nodes_free_tf}, as these regions change (i.e., move) with $t$.  However, we can show this change via the graph of $S$ shown in Figure~\ref{S_circular_nodes_free_tf}.

The AMPL--Ipopt suite has found the optimal terminal time as $t_f = 3.695$, correct to 3 decimal places (dp).  The control $v$ is found to be bang--bang with two switchings, taking on the sequence of values $\{6,10,6\}$, with the third arc being relatively small.  On the other hand, the control $u$ has three switchings, taking on the sequence of values $\{-2,u_{\mbox{\footnotesize sing}1}(t),u_{\mbox{\footnotesize sing}2}(t),2\}$, where the second and third arcs are singular.  These solutions, shown in Figures~\ref{v_circular_nodes_free_tf}--\ref{u_circular_nodes_free_tf}, are reconfirmed by Figures~\ref{sigma_v_circular_nodes_free_tf}--\ref{sigma_u_circular_nodes_free_tf} where the switching functions cross the $t$-axis at the places of the switchings, except when $u$ is singular in which case $\sigma_u$ is identically equal to zero, as expected.

The function $S$ takes on the sequence of values $\{s_{02}, s_{12}, s_{02}, s_{01}, s_{12}, s_{02}\}$, as can be seen in the graph of S in Figure~\ref{S_circular_nodes_free_tf}.  Along the singular subinterval, one first has $S(t) = s_{12}$ and then $S(t) = s_{02}$.  Therefore, $u_{\mbox{\footnotesize sing}1}(t) = 0$ since $S(t) = s_{12}$ first and then
\[
u_{\mbox{\footnotesize sing}2}(t) = 2\,\frac{((y - y_2)\cos\theta - (x - x_2)\sin\theta)}{\sigma_v} \neq 0
\]
for $S(t) = s_{02}$, using the expression in~\eqref{eq:u_sing} for singular control $u$.  These are in agreement with the singular control $u$ graphically shown in Figure~\ref{u_circular_nodes_free_tf}.

\section{Conclusion}
\label{sec:conclusion}
We have considered the optimal control problem of maximizing connectivity of a dynamical network consisting of two ground nodes and a UAV.  We have established that the optimal controls, the linear velocity $v$ and the angular velocity $u$ of the UAV, are of bang--bang and singular type.  We have ruled out the chattering phenomenon for $u$, if $v$ is not singular.  For some example scenarios, we presented numerical solutions and illustrated that they verify the maximum Principle and the ensuing results we have derived in this paper.

A natural extension of the model considered in this paper would be to consider more than two ground nodes, in which case, the definition of the function $\varphi$ would obviously be more involved and the subsequent analysis and numerical approach would be more challenging.

It would also be interesting to consider the $L^\infty$-norm of the function $\varphi$ instead of the $L^1$-norm of $\varphi$, which is expected to produce alternative optimal solutions to those obtained in this paper.

\section*{Acknowledgements}
We acknowledge useful discussions with Kin-Ping Hui and Damien Phillips especially for the mathematical modelling of the dynamical network we have studied in this paper.  We would like to offer our warm thanks to them for introducing us to this interesting problem.

\end{document}